\documentclass[11pt,a4paper,reqno]{amsart}
\usepackage[T1]{fontenc}
\usepackage{lmodern,amssymb,mathtools}
\usepackage[expansion=false]{microtype}
\usepackage[textwidth=148mm,textheight=238mm,centering]{geometry}
\usepackage{xcolor}
\definecolor{link}{RGB}{25,68,99}
\usepackage[colorlinks,linkcolor=link,citecolor=link,urlcolor=link]{hyperref}
\hypersetup{pdftitle={Boundary amenability and the Furstenberg--Hamana boundary of a permutation representation},pdfauthor={Jacopo Bassi}}
\allowdisplaybreaks[1]
\numberwithin{equation}{section}
\newtheorem{thm}{Theorem}[section]
\newtheorem{prop}[thm]{Proposition}
\newtheorem{cor}[thm]{Corollary}
\newtheorem{lem}[thm]{Lemma}
\newtheorem*{thma}{Theorem A}
\newtheorem*{thmb}{Theorem B}
\newtheorem*{thmc}{Theorem C}
\newtheorem*{thmd}{Theorem D}
\newcommand{\FH}{\mathsf{F}}
\newcommand{\iso}{\operatorname{Iso}}
\newcommand{\Spec}{\operatorname{Spec}}
\theoremstyle{remark}
\newtheorem{rem}[thm]{Remark}
\newtheorem{ex}[thm]{Example}
\newcommand{\G}{\Gamma}
\newcommand{\K}{\mathbb{K}}
\newcommand{\B}{\mathbb{B}}
\newcommand{\HH}{\mathcal H}
\newcommand{\Q}{\mathcal Q}
\newcommand{\C}{\mathbb C}
\newcommand{\Z}{\mathbb Z}

\newcommand{\ba}{\partial_\beta}
\newcommand{\fur}{\partial_F}
\newcommand{\BB}{\widetilde B}
\newcommand{\id}{\mathrm{id}}
\newcommand{\lr}{\mathrm{lr}}
\newcommand{\SL}{\mathrm{SL}}
\newcommand{\GL}{\mathrm{GL}}
\newcommand{\red}{C_r^*}
\newcommand{\BA}{\mathrm{(BA)}}
\newcommand{\TX}{\mathrm{(T}_X\mathrm{)}}
\newcommand{\HA}{\mathrm{(H}_{\mathrm{am}}\mathrm{)}}
\newcommand{\AO}{\mathrm{(AO)}}
\newcommand{\fd}{\Subset}
\DeclareMathOperator{\Prob}{Prob}
\DeclareMathOperator{\Ad}{Ad}
\DeclareMathOperator{\Comm}{Comm}
\DeclareMathOperator{\Fix}{Fix}
\DeclareMathOperator{\supp}{supp}

\DeclareMathOperator{\Span}{span}
\DeclareMathOperator{\Sym}{Sym}
\DeclareMathOperator{\diag}{diag}

\newcommand{\preprint}[1]{\href{https://arxiv.org/abs/#1}{arXiv:#1}}
\title[Boundary amenability and permutation representations]{Boundary amenability and the Furstenberg--Hamana\\ boundary of a permutation representation}
\author{Jacopo Bassi}
\address{Department of Mathematics, University of Tor Vergata, Via della Ricerca Scientifica 1, 00133 Roma, Italy}
\email{jacopo.bassi@mat.uniroma2.it}
\date{}
\newcommand{\Nuc}{\mathsf{N}}
\newcommand{\Env}{\mathsf{E}}
\begin{document}
\begin{abstract}
Let a countable group $\G$ act on an infinite set $X$. Motivated by the different characterizations of exactness of a group, we study the relation between amenability of the action of $\G$ on $\partial_\beta X$, amenability of the action on the Furstenberg boundary of the associated unitary representation, and the natural analogue of the Kalantar-Kennedy solution to Ozawa's conjecture on tight nuclear inclusions of exact $C^*$-algebras in the case of reduced group $C^*$-algebras.
\end{abstract}
\maketitle
\setcounter{tocdepth}{1}
\tableofcontents

\section{Introduction}

Exactness of a discrete group $\G$ can be characterized by topological
amenability of its action on the Stone--\v Cech remainder of $\G$,
as well as by amenability of its action on the Furstenberg
boundary~\cite{BO,KK}. For an exact group $\G$ the latter boundary
provides a nuclear $C^*$-algebra between
the reduced group $C^*$-algebra and its injective envelope. We ask how these facts are related for a general action on a set.

Let $\G$ act on an infinite set $X$. We denote
by $\ba X=\beta X\setminus X$ the Stone--\v Cech remainder of $X$ and
by $\pi_X$ the unitary representation of $\G$ on $\ell^2X$ given by
$\pi_X(s)\delta_x=\delta_{sx}$. We are interested in the relation
between amenability of the action of $\G$ on $\ba X$ and the properties
of the representation $\pi_X$ modulo the compact operators.

For the lifting characterization of amenability on $\ba X$ see Ozawa
\cite[Proposition~4.1]{OzK} and Anantharaman-Delaroche
\cite[Props.~5.11 and~5.13]{ADnotes}. Other aspects of this
question were considered in~\cite{Bameas,Ba}. A particular instance
is given by the action of $G\times G$ on an infinite group $G$ by left and right
translations. In this case the two properties one is led to compare
are bi-exactness and the Akemann--Ostrand property of $G$
\cite{AOoriginal,BO}.

We write
\[
  A_X=C^*(\pi_X(\G)),\qquad D_X=C^*(\ell^\infty X,\pi_X(\G)),
\]
where $\ell^\infty X$ acts on $\ell^2X$ by multiplication, and we denote
by $q_X$ the quotient map from the bounded operators $\B(\ell^2X)$
onto the Calkin algebra $\Q(\ell^2X)=\B(\ell^2X)/\K(\ell^2X)$, where
$\K(\ell^2X)$ denotes the compact operators. Whenever we write $q_X\pi_X\prec\lambda_\G$ we mean that
the homomorphism $s\mapsto q_X(\pi_X(s))$ extends to a $*$-homomorphism
on the reduced group $C^*$-algebra $\red(\G)$. Here $\lambda_\G$
denotes the left regular representation. For $S\subset X$ let
$\G_{(S)}=\bigcap_{x\in S}\G_x$ be its pointwise stabilizer.

Our first result is the following. Property~A is taken with respect
to the Schreier coarse structure of the action, recalled in
Section~\ref{sectBA}.

\begin{thma}
Let $\G$ be a discrete group acting on an infinite set $X$.
The following conditions are equivalent.
\begin{enumerate}
\item The action $\G\curvearrowright\ba X$ is topologically amenable.
\item $X$ has property~A and $\G_{(S)}$ is amenable for every infinite
      $S\subset X$.
\item $A_X$ is exact and $q_X\pi_X\prec\lambda_\G$.
\item $q_X(D_X)$ is nuclear and $q_X\pi_X\prec\lambda_\G$.
\end{enumerate}
\end{thma}

The author and Y.~Wang obtained the equivalence of (1) and (2)
independently for finitely generated groups acting on countably
infinite sets. In \cite[Theorem~1.2, (2) and (4)]{Wang} the stabilizer
condition is expressed in terms of points of $\ba X$. As far as this
equivalence is concerned, Theorem~A is stronger since it imposes no
restriction on the cardinality of $X$ or of $\G$, nor any finite
generation assumption. It gives in addition (3) and (4). The passage
to (3) uses a theorem of Nishikawa~\cite{Ni}.
We prove the equivalence of (1) and (2) directly. In lifting
probability measures from $X$ to $\G$ one has to compare different
choices of elements of $\G$ carrying one point into another. For a
fixed finite subset of $\G$ only finitely many intersections of this
set with stabilizers occur. It suffices to consider the intersections
which occur infinitely often.

We shall denote (1) by $\BA$, the condition on pointwise stabilizers
in (2) by $\HA$ and the weak containment in (3) by $\TX$.
We have $\BA\Rightarrow\TX\Rightarrow\HA$. In particular, in the
presence of property~A all three conditions are equivalent.

From now on in this introduction $\G$ and $X$ are countable.
Let $\sigma$ be a unitary representation of $\G$ on $\HH_\sigma$
and let $A_\sigma=C^*(\sigma(\G))$, so $A_{\pi_X}=A_X$. We denote by $B_\sigma$ the
Furstenberg--Hamana boundary of $\sigma$ in the sense of Bearden and
Kalantar~\cite{BK}, endowed with its Choi--Effros product.
Write $\FH_\sigma$ for amenability of the action of $\G$ on $B_\sigma$.
For a commutative boundary this means topological amenability of the
action on its spectrum. In general we use amenability in the sense of
Anantharaman-Delaroche, recalled in Section~\ref{FHsec}.

Let $Q_X=q_X(A_X)$ and choose a faithful unital representation $\rho$ of
$Q_X$. Put $\sigma_\rho(s)=\rho(q_X(\pi_X(s)))$. By Bearden and
Kalantar~\cite[Example~3.9]{BK}, $B_{\pi_X}$ is commutative. We put
$Z_X=\Spec B_{\pi_X}$. To discuss $\FH_{\sigma_\rho}$ we need no
multiplicative realization of $B_{\sigma_\rho}$ on $\HH_\rho$.

\begin{thmb}
For a nonzero unitary representation $\sigma$ of a countable group $\G$,
\[
 \FH_\sigma\quad\Longleftrightarrow\quad
 \G\text{ is exact and }\sigma\prec\lambda_\G
 \quad\Longleftrightarrow\quad B_\sigma\rtimes_r\G\text{ is nuclear}.
\]
For a countably infinite $\G$-set $X$ this gives
\begin{align*}
 \FH_{\pi_X}&\ \Longleftrightarrow\ 
     \G\curvearrowright\beta X\text{ is amenable}
 \ \Longleftrightarrow\ \BA\text{ and every }\G_x\text{ is amenable},\\
 \FH_{\sigma_\rho}&\ \Longleftrightarrow\ 
               \G\text{ is exact and }\TX .
\end{align*}
Moreover, denoting by $Z_X'$ the closed set of non-isolated points of $Z_X$,
\[
 \BA\quad\Longrightarrow\quad\G\curvearrowright Z_X'\text{ is amenable}.
\]
For a transitive action satisfying $\TX$ the converse holds.
\end{thmb}

Combining the two FH actions gives, for transitive $X$,
\begin{equation}\label{twoFHintro}
  \BA\quad\Longleftrightarrow\quad
     \FH_{\sigma_\rho}\ \text{and }\G\curvearrowright Z_X'
     \text{ is amenable}.
\end{equation}
For actions with several orbits we give a sufficient condition in
terms of the point stabilizers in Corollary~\ref{allmax}.

The first equivalence in Theorem~B is the criterion of Bearden and Kalantar
\cite[Theorem~3.27]{BK} with the assumption of a multiplicative
realization removed. We use the integration of equivariant
completely positive maps due to Buss, Echterhoff and Willett
\cite[Lemma~4.8]{BEW}. In particular
\begin{equation}\label{introchain}
 \FH_{\pi_X}\ \Longrightarrow\ \BA\ \Longrightarrow\
 \FH_{\sigma_\rho}\ \Longrightarrow\ \TX\ \Longrightarrow\ \HA .
\end{equation}
The first implication cannot be reversed, even for transitive actions
of finitely generated free groups (Example~\ref{basicfree}). As for
the second implication, we have
\begin{equation}\label{introlift}
 \BA\quad\Longleftrightarrow\quad
 \FH_{\sigma_\rho}\ \text{and }A_X\text{ is exact}
 \quad\Longleftrightarrow\quad
 \FH_{\sigma_\rho}\ \text{and }(\mathrm L),
\end{equation}
where $(\mathrm L)$ means that the inclusion of $Q_X$ in the Calkin
algebra admits a unital completely positive lift. We discuss the
relation with the lifting result of Ozawa and its formulation in
\cite{ADnotes} in Proposition~\ref{split}.

We turn to the question of nuclear embeddings. Throughout the paper
a ucp map is a unital completely positive map.

By a \emph{compatible realization} of $B_\sigma$ we mean a unital
injective $*$-homomorphism $j:B_\sigma\to\B(\HH_\sigma)$ satisfying
\[
        j(s\cdot b)=\sigma(s)j(b)\sigma(s)^*,\qquad s\in\G,\ b\in B_\sigma .
\]
When such a realization is given we put
\[
              \BB_{\sigma,j}=C^*(A_\sigma,j(B_\sigma)).
\]
We write $\BB_\sigma$ when the choice of $j$ is understood. The
inclusion of the range of a minimal equivariant projection as an
operator system need not preserve its Choi--Effros product.

Ozawa's conjecture~\cite{Oz} asks, for a separable unital exact
$C^*$-algebra $A$, for a nuclear $C^*$-algebra $N$ such that
$A\subset N\subset I(A)$, where $I(A)$ is the injective envelope of $A$.
For $A=\red(\G)$ and $\G$ exact, Kalantar and Kennedy~\cite{KK}
take $N=C(\fur\G)\rtimes_r\G$, where $\fur\G$ is the Furstenberg
boundary of $\G$. In \cite[\S3.4]{BK} Bearden and Kalantar ask
in which cases exactness of $A_\sigma$ implies nuclearity of
$\BB_\sigma$. We shall also consider the inclusion of this particular
algebra in the injective envelope.

For a unital inclusion of $C^*$-algebras $i:A\hookrightarrow B$, we say
that $B$ \emph{embeds in $I(A)$ over $A$} if there is a unital injective
$*$-homomorphism $\Phi:B\to I(A)$ satisfying $\Phi\circ i=\iota_A$,
where $\iota_A:A\hookrightarrow I(A)$ is the canonical inclusion.
We distinguish the two requirements
\begin{align*}
 \Nuc_{\sigma,j}&:\quad \BB_{\sigma,j}\ \text{is nuclear},\\
 \Env_{\sigma,j}&:\quad \BB_{\sigma,j}\ \text{is nuclear and embeds over }
                              A_\sigma\text{ into } I(A_\sigma).
\end{align*}

Thus $\Env_{\sigma,j}$ gives a solution to Ozawa's problem for
$A_\sigma$ with the prescribed algebra $\BB_{\sigma,j}$. A different
intermediate algebra may exist even when $\Nuc_{\sigma,j}$ fails.

We describe the situation for quasi-regular representations.
For $X=\G/H$, write $L=\Comm_\G(H)$, the set of $g\in\G$ for which
$H\cap gHg^{-1}$ has finite index in both $H$ and $gHg^{-1}$.
In this case we can identify the subspace occurring in Theorem~B.
\begin{thmc}
Suppose $H$ is non-amenable, $X=\G/H$ is infinite and
$q_X\pi_X\prec\lambda_\G$. Then $[L:H]<\infty$ and
\[
 B_{\pi_X}\simeq\ell^\infty(\G/L)
\]
equivariantly. Pullback by $\G/H\to\G/L$ followed by diagonal multiplication
gives a compatible realization. It is the only equivariant unital
completely positive map from $\ell^\infty(\G/L)$ to $\B(\ell^2X)$.
Under this identification $Z_X=\beta(\G/L)$ and $Z_X'=\ba(\G/L)$.
The action on $Z_X$ is not amenable. The algebra $\BB_{\pi_X}$ embeds in
$I(A_X)$ over $A_X$ and the following conditions are equivalent.
\begin{enumerate}
\item $\G\curvearrowright\ba X$ is amenable.
\item $\G\curvearrowright Z_X'$ is amenable.
\item $A_X$ is exact.
\item $\Nuc_{\pi_X}$ holds.
\item $\Env_{\pi_X}$ holds.
\end{enumerate}
Furthermore, $D_X$ embeds in $I(A_X)$ over $A_X$ exactly when $L=H$.
\end{thmc}

In particular, for a non-amenable stabilizer the assumption $\TX$
already gives the embedding, independently of exactness.
For every infinite homogeneous space $X=\G/H$ and every compatible
realization $j$ we obtain
\begin{equation}\label{mainN}
    \BA\quad\Longleftrightarrow\quad \HA\ \text{and }\Nuc_{\pi_X,j}
       \quad\Longleftrightarrow\quad \TX\ \text{and }\Nuc_{\pi_X,j}.
\end{equation}
For $H$ non-amenable we also have
\begin{equation}\label{mainE}
    \BA\quad\Longleftrightarrow\quad
      \HA\ \text{and there exists a compatible }j
                   \text{ satisfying }\Env_{\pi_X,j}.
\end{equation}
For amenable $H$, boundary amenability is equivalent to exactness of
$\G$. In this case the existence of $j$ on $\ell^2(\G/H)$ is a
separate question. For actions with several orbits even nuclearity
can depend on the choice of $j$ (Example~\ref{mix}).

Thus it is essential to distinguish $\BB_{\pi_X,j}$ from the abstract
crossed product of $B_{\pi_X}$ by $\G$. In Theorem~C the latter is
nonnuclear, even in the reduced norm. If $\FH_{\sigma_\rho}$ holds,
every compatible realization of $B_{\sigma_\rho}$ gives a nuclear
algebra. In this case $\BA$ is equivalent to $(\mathrm L)$ by
\eqref{introlift}.
We give a criterion in terms of matrix coefficients on the graphs of
the permutations and apply it to actions on trees. When there are
several orbits we also have to take into account certain representations
of the stabilizers (Theorem~\ref{maximal}).

Finally, the following result shows that exactness of the group image
alone does not suffice in the question of Bearden and Kalantar, even
for irreducible quasi-regular representations.

\begin{thmd}
There is a faithful transitive action of a finitely generated exact group on
a countably infinite set $X$ such that $A_X$ is exact and contains
$\K(\ell^2 X)$, while $B_{\pi_X}$ is infinite-dimensional with a unique
equivariant unital $*$-realization and $\BB_{\pi_X}$ is nonnuclear.
Nevertheless $A_X\subset D_X\subset I(A_X)$ with $D_X$ nuclear.
\end{thmd}

\section{Amenability on the Stone--\v Cech remainder}\label{sectBA}

In this section $\G$ is any discrete group and $X$ is any infinite
set on which $\G$ acts. All actions on sets are left actions.
On a discrete set $Z$, $\Prob(Z)$ denotes the nonnegative
unit vectors in $\ell^1(Z)$. On a compact space it denotes the regular Borel
probability measures with the weak$^*$ topology. We write $F\fd\G$ for a
finite subset. A unitary representation $\pi$ is \emph{tempered} if
$\pi\prec\lambda_\G$, where $\prec$ denotes weak containment. For a
homomorphism into the unitaries of a $C^*$-algebra we use the same convention,
composing with a faithful representation if necessary.

\subsection{Property A and stabilizers}
A subset of $X\times X$ is controlled if it is contained in the union
of the graphs of finitely many elements of $\G$. This defines the
Schreier coarse structure on $X$. If $\G$ is countable we can fix
a proper symmetric length $|\cdot|$ on $\G$, positive off the identity.
The same structure is defined by the extended metric
\[
        d_X(x,y)=\min\{|s|:sx=y\},\qquad \min\varnothing=\infty .
\]
In either case a family $(a_x)_{x\in X}$ of probabilities has bounded
propagation if $\supp a_x\subset Kx$ for a fixed finite $K\subset\G$.
We use the following notation.
\begin{itemize}
\item[\normalfont (A)] For each $F\fd\G$ and $\varepsilon>0$ there is
a family $a_x\in\Prob(X)$ of bounded propagation such that
$\sup_{x\in X,\,s\in F}\|a_{sx}-a_x\|_1<\varepsilon$.
\item[$\HA$] $\G_{(S)}$ is amenable for each infinite $S\subset X$.
\item[$\TX$] $\|q_X(\pi_X(f))\|\le\|\lambda_\G(f)\|$ for all
$f\in\C[\G]$.
\end{itemize}
Condition (A) is the probability formulation of Yu's property~A
\cite{Yu,Tu,Sako}. For the next lemma and Proposition~\ref{lift}
in the finitely generated, countable setting, see also
\cite[Propositions~2.1 and~2.2]{Wang}.
For a compact $\G$-space $U$, topological amenability means that there
is a net of continuous maps $m_i:U\to\Prob(\G)$ such that
$\sup_{u\in U}\|m_i(su)-s m_i(u)\|_1\to0$ for each $s\in\G$.
Here we use the norm topology on $\Prob(\G)$ and $(s m)(t)=m(s^{-1}t)$.
We denote amenability for $U=\ba X$ by $\BA$.

\begin{lem}\label{finite-simplex}
$\BA$ is equivalent to the following assertion for all $F\fd\G$ and
$\delta>0$. There are finite $K\subset\G$ and $E\subset X$ and probabilities
$m_x\in\Prob(K)$, $x\in X$, such that
\begin{equation}\label{defect}
 \|m_{sx}-s m_x\|_1<\delta\qquad(s\in F,\ x\notin E).
\end{equation}
\end{lem}
\begin{proof}
On the compact remainder, the range of a continuous field has uniformly
small mass outside a suitable finite set. Truncate to that set and renormalize,
starting with a smaller error. Extend the resulting field to $\beta X$ by
extending its coordinates and retracting onto the finite simplex. For each
$s\in F$ the defect is continuous. Its closed superlevel set at $\delta$
is disjoint from the remainder and hence finite. Conversely a field on $X$
with values in a finite simplex extends continuously to $\beta X$. On the
remainder \eqref{defect} gives the bound $\delta$, which can be chosen
arbitrarily small.
\end{proof}

\begin{lem}\label{collapse}
Fix $F\fd\G$. Let $(a_x)$ have bounded propagation and variation $<\delta$ from $x$
to $sx$ for $s\in F$ and $x$ off a finite set $E$. There exists a field of
bounded propagation with the same bound on all these pairs, including
$x\in E$.
\end{lem}
\begin{proof}
Let $V$ be the union of the supports at vertices in $E\cup FE$. For each
orbit $O$ meeting $V$, collapse $O\cap V$ onto one of its points. Extend
these maps by the identity to obtain $p:X\to X$. We have $p(x)\in Jx$ for a fixed
finite $J\subset\G$ since $V$ is finite and $p$ preserves orbits.
Hence $b_x=p_*a_x$ has uniformly bounded propagation.
Pushforward is contractive in $\ell^1$, and for $x\in E$ both $b_x$ and
$b_{sx}$ equal the same point mass.
\end{proof}

\begin{prop}\label{lift}
One has $\BA\Rightarrow\mathrm{(A)}$ and
$\mathrm{(A)}+\HA\Rightarrow\BA$.
\end{prop}
\begin{proof}
For the first implication fix $\varepsilon>0$ and use
Lemma~\ref{finite-simplex} with $0<\delta<\varepsilon$. We
set $P_x(h)=h^{-1}x$. Then $a_x=(P_x)_*m_x$ is supported in $K^{-1}x$.
Since $P_{sx}(sh)=P_x(h)$,
$\|a_{sx}-a_x\|_1\le\|m_{sx}-sm_x\|_1$. Apply Lemma~\ref{collapse}.

For the converse fix $F\fd\G$ and $\delta>0$. Choose property A probabilities
$a_x$ of variation $<\delta$ on $F$. There is a finite symmetric $J\subset\G$
such that for $y\in\supp a_x$ one can choose $r_{x,y}\in J$ with
$r_{x,y}y=x$. Put
\[
 W=J^{-1}FJ,\qquad P_y=W\cap\G_y.
\]
The map $y\mapsto P_y$ takes finitely many values. For each value $P$ with
infinite fibre, $\langle P\rangle$ fixes that fibre pointwise and is
amenable by $\HA$. Choose a finitely supported probability $\eta^P$ on
$\langle P\rangle$ with $\|h\eta^P-\eta^P\|_1<\delta$ for $h\in P$.
The union $E_0$ of the finite fibres is finite. Set $\eta_y=\eta^{P_y}$
off $E_0$ and $\eta_y=\delta_e$ on $E_0$. All these measures have support
in a common finite set. Define
\[
                     m_x=\sum_{y\in\supp a_x} a_x(y) r_{x,y}\eta_y.
\]
For $x\notin JE_0$ and $y\in\supp a_x\cap\supp a_{sx}$ we have
$y\notin E_0$ and $r_{sx,y}^{-1}sr_{x,y}\in P_y$. Pair the mass
$\min(a_{sx}(y),a_x(y))$ at each such $y$. The two translated probabilities
on this part differ by less than $\delta$ in norm. The unpaired masses
contribute at most the variation of $a$. Thus
\[
  \|m_{sx}-sm_x\|_1
    \le \|a_{sx}-a_x\|_1
           +\delta\sum_y\min(a_{sx}(y),a_x(y))<2\delta .
\]
Uniform finite support and Lemma~\ref{finite-simplex} finish the proof.
\end{proof}

\subsection{Stabilizers and the Calkin quotient}
Condition $\HA$ is equivalent to amenability of the stabilizer of each
$z\in\ba X$. Indeed, for $s\in\G$ and an ultrafilter $z$ on $X$,
Kat\v etov's fixed point formula~\cite[Proposition~1]{Kat} gives
\[
                  sz=z \quad\Longleftrightarrow\quad \Fix_X(s)\in z .
\]
For a nonprincipal ultrafilter $z$, every finite subset of $\G_z$ consequently fixes an infinite
set. Amenability is local on finitely generated subgroups. Conversely,
any infinite set belongs to a free ultrafilter fixed by its pointwise
stabilizer.

\begin{prop}\label{chain}
One has $\BA\Rightarrow\TX\Rightarrow\HA$.
\end{prop}
\begin{proof}
Multiplication modulo compacts represents
$C(\ba X)=\ell^\infty X/c_0X$ faithfully in the Calkin algebra.
Together with $q_X\pi_X$ it gives a covariant pair. Under $\BA$ the full
and reduced crossed products agree~\cite[Theorem~5.3]{AD02}. Restriction of the
integrated map to the reduced group algebra gives $\TX$.

Let $S\subset X$ be infinite and $V=\G_{(S)}$. A weak$^*$ cluster point
of the vector states at distinct $\delta_{x_n}$ with $x_n\in S$ kills the
compacts and takes value one at every $\pi_X(v)$ for $v\in V$. By $\TX$
it induces a state on $\red(\G)$ whose restriction to $\red(V)$ agrees with
the trivial character on $\C[V]$. Here $\lambda_\G|_V$ is a multiple of
$\lambda_V$. Hence $1_V\prec\lambda_V$, proving amenability~\cite{Hul}.
\end{proof}

\begin{prop}\label{roe}
Condition (A), exactness of $A_X$, nuclearity of $D_X$ and nuclearity of
$q_X(D_X)$ are equivalent.
\end{prop}
\begin{proof}
One has $D_X=C_u^*(X)$, the uniform Roe algebra of the Schreier structure.
Indeed the support of a bounded finite-propagation operator is covered by
finitely many graphs. Assign each matrix entry to the first graph containing
it in a fixed enumeration. The resulting summands are diagonal multipliers
times permutation unitaries. The converse inclusion follows from the definition of the generators.

For uniformly locally finite coarse spaces, property~A is equivalent to
nuclearity of the uniform Roe algebra by Sako~\cite[Theorems~4.2
and~4.3]{Sako}. See also~\cite[Theorem~5.3]{STY} in the metric case.
Uniform local finiteness follows here from $|Fx|\leq |F|$ for each
finite $F\subset\G$. The equivalence of (A) with exactness of $A_X$
is Nishikawa's theorem~\cite[Theorem~A]{Ni}.
Finally
\[
 D_X\cap\K(\ell^2X)=
       \bigoplus_{O\in\G\backslash X}^{c_0}\K(\ell^2O).
\]
The group unitaries and the diagonal generate the matrix units within each orbit and
preserve the orbit decomposition. A compact block diagonal operator has
compact blocks with norms vanishing at infinity. Nuclearity passes to
quotients and is preserved under extensions of nuclear algebras.
\end{proof}

\begin{proof}[Proof of Theorem A]
Propositions~\ref{lift} and~\ref{chain} give
$\BA\Leftrightarrow\mathrm{(A)}+\HA\Leftrightarrow\mathrm{(A)}+\TX$.
Proposition~\ref{roe} gives the two operator-algebraic formulations.
\end{proof}

\section{Boundary realizations and injective envelopes}\label{envelopes}

From now on $\G$ and $X$ are countable, and $X$ is infinite. We consider nonzero unitary representations and unital
inclusions of $C^*$-algebras. Recall that a group $\G$ is exact if
$\red(\G)$ is exact, or equivalently if $\G$ admits an amenable
action on a nonempty compact space~\cite[Ch.~5]{BO}.

\subsection{Two rigidity arguments}
For a representation $\pi$ on $\HH$ equip $\B(\HH)$ with the action
$\Ad\pi$. Compare equivariant ucp
endomorphisms of $\B(\HH)$ by the pointwise order of the seminorms
$T\mapsto\|\Phi(T)\|$. A minimal such map exists, is idempotent and has
range $B_\pi$, unique up to equivariant complete order isomorphism.
The range has the Choi--Effros product $b\circ c=\Phi(bc)$ and is
equivariantly rigid, meaning that its only equivariant ucp endomorphism is
the identity~\cite[Propositions~3.3 and~3.4]{BK}. For the product see~\cite{CEprod}.
In what follows a $*$-homomorphism on this range is always
understood with respect to the product $\circ$. A complete order embedding is a ucp map which is
injective and whose inverse on its range is completely positive.
In particular, it reflects positivity at every matrix level.

Recall that $I(A)$ is injective as an operator system and rigid over $A$.
It is also essential over $A$, i.e.\ a ucp map out of $I(A)$ completely
isometric on $A$ is completely isometric on all of $I(A)$~\cite{Ha}.
The criterion below for unital inclusions is a consequence of Hamana's
characterization and uniqueness of the injective envelope
\cite[Lemma~3.7 and Theorem~4.1]{Ha}. For the inclusion
$\mathcal O_2\subset\mathcal Q_2$, see Bassi and Conti
\cite[Proposition~2.5 and Corollary~2.6]{BC}.

\begin{lem}\label{essential}
For $A\subset B$, the following are equivalent.
\begin{enumerate}
\item $B$ admits a $*$-embedding into $I(A)$ over $A$.
\item $B$ is essential over $A$ as an operator system.
\item Some ucp extension $\theta:B\to I(A)$ of the inclusion $A\to I(A)$ is a complete
order embedding.
\item $I(B)$ is $*$-isomorphic to $I(A)$ over $A$.
\end{enumerate}
\end{lem}

\begin{rem}
Every complete order embedding $\theta:B\to I(A)$ as in (3) is multiplicative. Indeed, the ucp
extensions of $\theta$ and of $\theta^{-1}$ to the two injective
envelopes are inverse by rigidity, hence are $*$-isomorphisms
by the Schwarz inequality~\cite{Choi}.
\end{rem}

\begin{lem}\label{rigid}
Let $D\subset\B(\HH)$ be a unital $\Ad\pi$-invariant $C^*$-subalgebra.
Suppose the inclusion is the unique equivariant ucp map $D\to\B(\HH)$.
Then $C^*(A_\pi,D)$ embeds in $I(A_\pi)$ over $A_\pi$. If in addition
there is an equivariant ucp projection $\B(\HH)\to D$, then $D$ realizes
$B_\pi$ with the ordinary product.
\end{lem}
\begin{proof}
Extend the inclusion of $A_\pi$ to a ucp map
$\theta:C^*(A_\pi,D)\to I(A_\pi)$, and extend the concrete representation
of $A_\pi$ to a ucp map $\eta:I(A_\pi)\to\B(\HH)$. Both are bimodular
over $A_\pi$ by the multiplicative-domain theorem~\cite{Choi}. Thus $\eta\theta$ is
equivariant and fixes $D$ by uniqueness. Its multiplicative domain contains
both generating algebras, so it is the inclusion on their generated algebra.
Thus $\eta$ restricts to a completely positive inverse on the range
of $\theta$. Apply Lemma~\ref{essential}(3).

Write $E$ for the projection in the second assertion. If $\Phi$ is an
equivariant ucp endomorphism dominated by $E$ in seminorm, then
$\ker E\subset\ker\Phi$, so $\Phi=\Phi E$. Uniqueness gives
$\Phi|_D=\id$, hence $\Phi=E$. Therefore $E$ is minimal. Since its range
is a $C^*$-subalgebra, its Choi--Effros product is ordinary multiplication.
\end{proof}

The uniqueness assumption of Lemma~\ref{rigid} is $\G$-tightness of the inclusion in the sense
of~\cite{HK}. Bearden and Kalantar~\cite[Prop.\ 3.19]{BK} embed the
coefficient operator system in $I(A_\pi)$. Lemma~\ref{rigid} deals with
the multiplication in the algebra generated by specified operators.

\subsection{Tempered representations}\label{tempsect}
Recall that $\fur\G$ is the universal minimal strongly proximal compact
$\G$-space. Strong proximality means that the orbit closure of each
probability measure contains a point mass.
When $\sigma\prec\lambda_\G$ is nonzero, $B_\sigma\simeq C(\fur\G)$
by~\cite[Th.\ 3.20]{BK}. This is the $\G$-injective envelope of the scalars,
hence is equivariantly injective and rigid. For exact $\G$, amenability
of the action on $\fur\G$ gives nuclearity of every $\BB_{\sigma,j}$
by integration of the covariant pair. The next proposition gives sufficient
conditions for the inclusion into the ordinary injective envelope.

\begin{prop}\label{tempered}
Suppose $\G$ is exact, $0\ne\sigma\prec\lambda_\G$ and a compatible realization
$j$ is given. Write $D=j(C(\fur\G))$ and $B=\BB_{\sigma,j}$.
Each of the following implies that $B$ embeds in $I(A_\sigma)$ over $A_\sigma$.
\begin{enumerate}
\item $\lambda_\G\prec\sigma$.
\item There is a faithful $\G$-equivariant conditional expectation $E:B\to D$.
\end{enumerate}
In case (1) the integrated map $C(\fur\G)\rtimes_r\G\to B$ is an isomorphism.
\end{prop}
\begin{proof}
By amenability the full and reduced crossed products agree. In (1) the
integrated map is faithful on $\red(\G)$. By~\cite[Th.\ 4.6]{KK}
the reduced crossed product embeds in $I(\red(\G))$ over $\red(\G)$,
so Lemma~\ref{essential} gives faithfulness on the crossed product.

For (2) take a ucp extension $\theta:B\to I(A_\sigma)$ fixing $A_\sigma$.
Here $\G$ acts on $I(A_\sigma)$ by conjugation by $\sigma(s)$,
$s\in\G$. Bimodularity over $A_\sigma$ makes $\theta$ equivariant. Extend $E|_{A_\sigma}$
to an equivariant ucp map $P:I(A_\sigma)\to D$ by $\G$-injectivity.
Rigidity gives $P\theta|_D=\id$. Hence $P\theta$ and $E$ are
$D$-bimodular, and agree on $A_\sigma$. Covariance implies
$B=\overline{\Span}\{\sigma(s)d:s\in\G,\ d\in D\}$, so $P\theta=E$.

We spell out the order argument. Fix $n\ge1$ and $b=b^*\in M_n(B)$
such that $\theta_n(b)\ge0$, where subscripts denote amplifications.
Put $u_s=1_n\otimes\sigma(s)$. For every finite $S\subset\G$ we have
\[
 [E_n(u_s^*bu_t)]_{s,t\in S}
   =[P_n(u_s^*\theta_n(b)u_t)]_{s,t\in S}\ \geq 0 ,
\]
by bimodularity of $\theta$ and complete positivity of $P$. Multiplying
on the right by a column $(d_t)_{t\in S}$ with $d_t\in M_n(D)$ and
on the left by its adjoint gives
\[
              E_n(v^*bv)\geq0,\qquad v=\sum_{t\in S}u_t d_t .
\]
Such $v$ are dense in $M_n(B)$. Taking $v=b_-$ gives
$-E_n(b_-^3)\ge0$. Since $E_n$ is faithful, $b_-=0$. Faithfulness
here follows by looking at the diagonal entries of a positive matrix.
Thus $\theta_n$ reflects positivity for every $n$. Applying this also
to both signs of a selfadjoint element in the kernel proves injectivity.
The inverse on the range is completely positive, as required in
Lemma~\ref{essential}(3).
\end{proof}

Put $Q_X=q_X(A_X)$. Given a faithful unital $*$-representation
$\rho:Q_X\to\B(\HH_\rho)$, we shall write
\begin{equation}\label{calkrep}
      \sigma_\rho(s)=\rho\big(q_X(\pi_X(s))\big),\qquad s\in\G .
\end{equation}
Thus $A_{\sigma_\rho}=\rho(Q_X)$ and $\TX$ means precisely that
$\sigma_\rho$ is tempered for one, or equivalently every, such $\rho$.

\begin{cor}\label{calregular}
Suppose $\G$ is infinite and exact and $\TX$ holds. If $\G$ is
$C^*$-simple or $\lambda_\G\prec\pi_X$, the map
$\lambda_s\mapsto q_X(\pi_X(s))$ gives an isomorphism
$\red(\G)\simeq Q_X$. For each faithful unital $\rho$ and each
compatible $j$ for $\sigma_\rho$ we have
\[
        \BB_{\sigma_\rho,j}\simeq C(\fur\G)\rtimes_r\G
             \quad\text{and}\quad \Env_{\sigma_\rho,j}.
\]
There is at least one choice of $\rho$ admitting such a $j$.
\end{cor}
\begin{proof}
Simplicity gives faithfulness on $\red(\G)$. In the second case the canonical
surjection $r:A_X\to\red(\G)$ kills $A_X\cap\K(\ell^2X)$. Indeed, for
any finite-rank projection $p$ in this ideal, $pA_Xp$ is finite-dimensional,
so $r(p)\red(\G)r(p)$ and its weak closure $r(p)L(\G)r(p)$ are
finite-dimensional. Diffuseness of $L(\G)$ for infinite $\G$ gives
$r(p)=0$~\cite[Prop.\ 8.1]{Th}. Spectral approximation of positive compacts
proves the assertion. Hence $\lambda_\G\prec q_X\pi_X$. In both cases
$q_X(A_X)\simeq\red(\G)$. The assertion for a given $j$ now follows from
Proposition~\ref{tempered}(1). For existence take $\rho$ to be the
inverse isomorphism followed by the regular representation, and use
the diagonal
embedding $f\mapsto(s\mapsto f(sy))$ with $y\in\fur\G$, which is faithful
by minimality.
\end{proof}

\subsection{The full permutation diagonal}
\begin{prop}\label{fullD}
For transitive $X$, the algebra $D_X$ embeds into $I(A_X)$ over $A_X$ if
and only if $\K(\ell^2X)\subset A_X$. In this case $I(A_X)=\B(\ell^2X)$
over $A_X$, and $D_X$ is nuclear exactly when $A_X$ is exact.
\end{prop}
\begin{proof}
For a unital concrete $C^*$-algebra $A\subset\B(\HH)$, the inclusion
realizes $\B(\HH)$ as $I(A)$ precisely when $\K(\HH)\subset A$
by Hamana~\cite[Example~5.3]{Ha}. Transitivity gives
$\K(\ell^2X)\subset D_X$. Apply Lemma~\ref{essential}(4) to
$A_X\subset D_X$ and the same criterion to $A_X$.
The last assertion is Proposition~\ref{roe}.
\end{proof}

\subsection{A lifting criterion for the Calkin representation}
It matters whether $\sigma$ denotes $\pi_X$ or a representation of the
algebra $Q_X$ as in \eqref{calkrep}. In the latter case the kernel discarded in passing
to $Q_X$ must be taken into account. Let $(\mathrm{L})$ denote the existence
of a ucp map $u:Q_X\to\B(\ell^2X)$ such that $q_Xu$ is the inclusion of
$Q_X$ into $\Q(\ell^2X)$.

\begin{prop}\label{split}
The algebra $A_X$ is exact if and only if $Q_X$ is exact and
$(\mathrm{L})$ holds. In particular, if $\G$ is exact and $\TX$
holds, the lifting criterion of Ozawa~\cite[Prop.~4.1]{OzK}, as
presented by Anantharaman-Delaroche~\cite[Props.~5.11 and~5.13]{ADnotes},
can be written on the image $Q_X$ as
\[
                        \BA\quad\Longleftrightarrow\quad(\mathrm{L}).
\]
\end{prop}
\begin{proof}
Suppose $A_X$ is exact. Then its quotient $Q_X$ is exact
\cite[Corollary~IV.3.4.20]{Blackadar}. The kernel of $A_X\to Q_X$
is a $C^*$-algebra of compact operators, hence nuclear. Since $Q_X$
is separable, the quotient admits a completely positive contractive
section by~\cite[Corollary~IV.3.2.8]{Blackadar}. Adding a state times
the defect at the unit gives a unital section, and hence $(\mathrm L)$.

Conversely, $(\mathrm L)$ makes the extension
\[
 0\longrightarrow\K(\ell^2X)\longrightarrow A_X+\K(\ell^2X)
      \xrightarrow{\,q_X\,}Q_X\longrightarrow0
\]
semisplit, since $q_X^{-1}(Q_X)=A_X+\K(\ell^2X)$. If $Q_X$ is exact,
so is the middle algebra by~\cite[Theorem~IV.3.4.21]{Blackadar},
and therefore so is its subalgebra $A_X$.

For the last assertion write $\iota:Q_X\hookrightarrow\Q(\ell^2X)$
for the inclusion. Under $\TX$ there is a surjection
$\kappa:\red(\G)\to Q_X$ with $\kappa(\lambda_s)=q_X(\pi_X(s))$.
Ozawa's criterion cited above requires a ucp lift of $\iota\kappa$,
that is, a map $\varphi:\red(\G)\to\B(\ell^2X)$ with
\begin{equation}\label{ozlift}
        \varphi(\lambda_s)-\pi_X(s)\in\K(\ell^2X)\qquad(s\in\G).
\end{equation}
Thus $(\mathrm L)$ gives $\BA$ by taking $\varphi=u\kappa$.
Conversely $\BA$ gives exactness of $A_X$ by Theorem~A and hence
$(\mathrm L)$ by the first part. This argument produces a lift on
$Q_X$ even when the given $\varphi$ does not factor through $\kappa$.
\end{proof}

For example, consider the trivial action of $\Z$ on an infinite
countable set. Then $\red(\Z)=C(\mathbb T)$, $Q_X=\C$ and
$\kappa(f)=f(1)$. For a rank-one projection $p$ on $\ell^2X$,
\[
                 \varphi(f)=f(1)(1-p)+f(-1)p
\]
is even a unital $*$-homomorphism satisfying \eqref{ozlift}. It does
not vanish on $\ker\kappa$. The lift of $\iota$ in this example is
simply the scalar inclusion.

\begin{thm}\label{calkLift}
Let $\sigma=\sigma_\rho$ be as in \eqref{calkrep}. For any compatible
$j$ on $\HH_\sigma$,
\[
            \BA\quad\Longleftrightarrow\quad
                  \HA,\quad(\mathrm{L})\quad\text{and}\quad\Nuc_{\sigma,j}.
\]
If $\lambda_\G\prec\pi_X$ or if $\G$ is non-amenable and
$C^*$-simple, the equivalence holds
also with $\Env_{\sigma,j}$ in place of $\Nuc_{\sigma,j}$. Under $\BA$
and either additional hypothesis one can choose $\rho$ admitting such a $j$.
\end{thm}
\begin{proof}
By Theorem~A and Proposition~\ref{split}, $\BA$ gives $\HA$, $\TX$
and $(\mathrm{L})$. Amenability on the nonempty compact remainder gives
exactness of $\G$. Hence $\sigma$ is tempered for an exact group and
$\Nuc_{\sigma,j}$ holds by Section~\ref{tempsect}. Conversely
$\Nuc_{\sigma,j}$ implies exactness of $Q_X\simeq A_\sigma$.
Together with $(\mathrm{L})$ this gives exactness of $A_X$, hence
(A). Now use $\HA$ and Theorem~A. For the last assertions apply
Corollary~\ref{calregular} if $\G$ is infinite. For finite $\G$
the boundary is scalar and $A_\sigma$ is finite dimensional.
\end{proof}

The example following Corollary~\ref{normals} shows that
$\HA$ is needed here, even when $(\mathrm L)$ and
$\Env_{\sigma,j}$ both hold.

\subsection{A criterion in terms of matrix coefficients}
The equivalence of (1) and (2) below is due to Ozawa
\cite[Proposition~4.1]{OzK}, see also Anantharaman-Delaroche
\cite[Props.~5.11 and~5.13]{ADnotes}. We give a local version in
which the ucp map may depend on the accuracy and we test a single
entry in each column. Compare~\cite[Proposition~4.3]{Ba}.

\begin{prop}\label{coefficient}
Let $\G$ be exact. The following conditions are equivalent.
\begin{enumerate}
\item The action on $\ba X$ is amenable.
\item There is a ucp map $u:\red(\G)\to\B(\ell^2X)$ such that
      $u(\lambda_s)-\pi_X(s)$ is compact for every $s\in\G$.
\item For every $F\fd\G$ and $\varepsilon>0$ there are a ucp map
      $u:\red(\G)\to\B(\ell^2X)$ and a finite $E\subset X$ such that
\begin{equation}\label{singleentry}
      \operatorname{Re}\langle u(\lambda_s)\delta_x,\delta_{sx}\rangle
            >1-\varepsilon\qquad (s\in F,\ x\notin E).
\end{equation}
\end{enumerate}
\end{prop}
\begin{proof}
In view of the cited result we need only show (2)$\Rightarrow$(3)
and (3)$\Rightarrow$(1).
That (2) implies (3) follows from $\|K\delta_x\|\to0$ as $x$ goes to
infinity for every compact operator $K$.

Suppose (3) holds and fix $F$ and $\varepsilon$. Extend $u$ to a ucp
map on $\B(\ell^2\G)$ by Arveson's theorem~\cite{Arv} and write the extension
as $V^*\rho(\,\cdot\,)V$, where $V$ is an isometry and $\rho$ is a
unital $*$-representation~\cite{Stin}. Put $\xi_x=V\delta_x$. By \eqref{singleentry},
\[
          \|\rho(\lambda_s)\xi_x-\xi_{sx}\|^2<2\varepsilon
                  \qquad(s\in F,\ x\notin E).
\]
Since $\G$ is exact, its action on $\beta\G$ is amenable~\cite{BO}. As in
Lemma~\ref{finite-simplex}, choose a finite $K\subset\G$ and a field
$h_g\in\Prob(K)$ such that $\|h_{sg}-s h_g\|_1<\varepsilon$ for
all $g\in\G$, $s\in F$. Here we use amenability on all of $\beta\G$.
For $t\in\G$ denote by $M_t$ the multiplier on $\ell^2\G$ associated
with $g\mapsto h_g(t)$ and put
\[
           m_x(t)=\langle \rho(M_t)\xi_x,\xi_x\rangle .
\]
Then $m_x\in\Prob(K)$. Replacing $\xi_{sx}$ by $\rho(\lambda_s)\xi_x$
in the definition of $m_{sx}$ changes the probability by at most
$2\sqrt{2\varepsilon}$ in $\ell^1$-norm. Indeed the map
$(c_t)_{t\in K}\mapsto\sum_t c_t\rho(M_t)$ is unital and positive,
and the two vector states differ in norm by at most twice the distance
of the vectors. The new probability differs from $s m_x$ by at most
$\varepsilon$, since $\lambda_s^*M_t\lambda_s$ is multiplication
by $g\mapsto h_{sg}(t)$ and
\[
    \sum_{t\in K\cup sK}|\lambda_s^*M_t\lambda_s-M_{s^{-1}t}|
       \leq\varepsilon 1 .
\]
Consequently $\|m_{sx}-s m_x\|_1\le 2\sqrt{2\varepsilon}+\varepsilon$
off $E$. Lemma~\ref{finite-simplex} gives (1).
\end{proof}

In particular, the map in (2) can always be chosen to factor through
$Q_X$, even if the original map in (2) does not vanish on the kernel
of $\red(\G)\to Q_X$.

\section{Amenability on the Furstenberg--Hamana boundary}\label{FHsec}

\subsection{The action on the abstract boundary}
Let $D$ be a unital $C^*$-algebra with an action $\alpha$ of $\G$.
We use amenability in the sense of Anantharaman-Delaroche. For
discrete groups this means that there is an equivariant conditional
expectation
\[
  \ell^\infty\G\,\overline\otimes\, Z(D^{**})\longrightarrow Z(D^{**}),
\]
where $Z(D^{**})$ denotes the centre, the action on the left is
diagonal and the inclusion is
$z\mapsto 1\otimes z$. For commutative $D$ this agrees with
topological amenability on its spectrum~\cite{AD02,OS}.

\begin{lem}[{\cite[Lemma~4.8]{BEW}}]\label{covdil}
Let $\sigma$ be a unitary representation of $\G$ and let
$\psi:D\to\B(\HH_\sigma)$ be an equivariant ucp map for $\Ad\sigma$.
There is a ucp map
\[
 D\rtimes\G\longrightarrow\B(\HH_\sigma),\qquad
                  \sum_s d_su_s\longmapsto\sum_s\psi(d_s)\sigma(s).
\]
\end{lem}

If the full and reduced crossed products agree, the restriction of
this map to $\red(\G)$ sends $\lambda_s$ to $\sigma(s)$ and is a
$*$-homomorphism, since it is multiplicative on $\C[\G]$. In particular
$\sigma\prec\lambda_\G$. This applies to every amenable action on $D$
by Anantharaman-Delaroche~\cite[Proposition~4.8]{AD87}.

\begin{thm}\label{fhcriterion}
For every nonzero unitary representation $\sigma$ the following
conditions are equivalent.
\begin{enumerate}
\item $\FH_\sigma$ holds.
\item $\G$ is exact and $\sigma\prec\lambda_\G$.
\item $\G$ is exact and $B_\sigma\simeq C(\fur\G)$ equivariantly.
\item $B_\sigma\rtimes\G$ is nuclear.
\item $B_\sigma\rtimes_r\G$ is nuclear.
\item $\G$ is exact and the full and reduced crossed products of
      $B_\sigma$ by $\G$ coincide canonically.
\item The action on the spectrum of the centre of $B_\sigma$ is
      topologically amenable.
\item For some nonempty compact amenable $\G$-space $K$ there exists
      an equivariant ucp map $C(K)\to\B(\HH_\sigma)$.
\end{enumerate}
If these conditions hold, $\Nuc_{\sigma,j}$ holds for every compatible
realization $j$.
\end{thm}
\begin{proof}
There is always an equivariant ucp map
$B_\sigma\to\B(\HH_\sigma)$, namely the inclusion of the range of
a minimal projection with its operator system structure. Thus either
(1) or (6) gives $\sigma\prec\lambda_\G$ by Lemma~\ref{covdil}.
By Bearden and Kalantar~\cite[Theorem~3.20]{BK} the boundary is then
equivariantly isomorphic to $C(\fur\G)$. In case (1) the action on
this compact space is amenable, so $\G$ is exact. This gives
(1)$\Rightarrow$(2), (6)$\Rightarrow$(2) and (2)$\Rightarrow$(3).
For an exact group the action on $\fur\G$ is amenable~\cite{KK}.
Consequently (3) implies (1) and (4), and (4) implies (5) by passage
to a quotient.

Suppose (5) holds. The reduced group algebra is a subalgebra and the
coefficient algebra is the range of a conditional expectation. Thus
$\G$ is exact and $B_\sigma$ is nuclear. By
\cite[Definition~6.1 and Proposition~6.4]{AD02} the full and reduced
crossed products agree (take the auxiliary algebra to be $\C$ in
that definition). This gives (6).

Clearly (3) implies (7). Restricting the operator system inclusion to
the centre gives (7)$\Rightarrow$(8). Finally (8) gives exactness
of $\G$ by the existence of $K$ and temperedness by
Lemma~\ref{covdil} applied to $C(K)$. This proves (2). In particular
the equivalence with amenability on the centre here uses the special
nature of the FH-boundary.

A compatible realization, when given, yields a surjection
\begin{equation}\label{integrate}
 B_\sigma\rtimes\G\longrightarrow\BB_{\sigma,j},\qquad
                       b u_s\longmapsto j(b)\sigma(s).
\end{equation}
The assertion follows from (4).
\end{proof}

\begin{rem}\label{bkvariation}
Bearden and Kalantar~\cite[Theorem~3.27]{BK} prove the equivalence of
(1) and (2) assuming that the boundary is $C^*$-embeddable. Lemma~\ref{covdil} only requires the equivariant ucp inclusion
of the boundary as an operator system. A compatible realization is
needed for the $*$-homomorphism in \eqref{integrate}. Under (1),
Proposition~\ref{tempered} gives $\Env_{\sigma,j}$ for every such
realization if $\lambda_\G\prec\sigma$.
\end{rem}

\subsection{The permutation representation and the Calkin representation}

\begin{prop}\label{fhcomparison}
For any action $\G\curvearrowright X$ we have
\begin{align*}
 \FH_{\pi_X}
  &\ \Longleftrightarrow\ \G\text{ is exact and }\G_x
       \text{ is amenable for every }x\in X\\
  &\ \Longleftrightarrow\ \G\curvearrowright\beta X\text{ is amenable}\\
  &\ \Longleftrightarrow\ \BA\text{ and }\G_x
       \text{ is amenable for every }x\in X ,\\
 \FH_{\sigma_\rho}
  &\ \Longleftrightarrow\ \G\text{ is exact and }\TX .
\end{align*}
In particular \eqref{introchain} and \eqref{introlift} hold. Under
property~A of $X$ we have
\[
            \BA\ \Longleftrightarrow\ \FH_{\sigma_\rho}\
                   \Longleftrightarrow\ \TX\ \Longleftrightarrow\ \HA .
\]
\end{prop}
\begin{proof}
By Bekka and Kalantar~\cite[Corollary~2.3]{BeK}, the direct sum of
the quasi-regular representations of the orbits is tempered precisely
when all point stabilizers are amenable. Apply Theorem~\ref{fhcriterion}.

An equivariant ucp map $C(K)\to C(M)$ induces an equivariant continuous
map $M\to\Prob(K)$. Hence amenability on $K$ implies amenability on
$M$ by Kalantar and Kennedy~\cite[Lemma~4.4]{KK}. Apply this to
the equivariant ucp inclusion $B_{\pi_X}\to\ell^\infty X=C(\beta X)$
of~\cite[Example~3.9]{BK}. Thus $\FH_{\pi_X}$ implies amenability on
$\beta X$. The latter gives $\BA$ by restriction and amenability of
all $\G_x$. Conversely $\BA$ implies exactness of $\G$, since $\ba X$
is nonempty.

Apply Theorem~\ref{fhcriterion} to \eqref{calkrep} for the second
representation. Now use Proposition~\ref{chain}, Theorem~A and
Proposition~\ref{split}. The last assertion follows from Theorem~A
and the fact that $\BA$ implies exactness of $\G$.
\end{proof}

When $j$ is given for $\sigma_\rho$, Theorem~\ref{calkLift} and
\eqref{introlift} give, under $(\mathrm L)$,
\[
 \BA\quad\Longleftrightarrow\quad\FH_{\sigma_\rho}
 \quad\Longleftrightarrow\quad\HA\ \text{and }\Nuc_{\sigma_\rho,j}.
\]
Under either additional hypothesis of Theorem~\ref{calkLift} one can replace
$\Nuc$ by $\Env$. The first equivalence makes sense even in the
absence of $j$.

\subsection{The non-isolated points of the spectrum}

\begin{prop}\label{derived}
The algebra $B_{\pi_X}$ is commutative. Put $Z_X=\Spec B_{\pi_X}$,
$Z_X'=Z_X\setminus\iso(Z_X)$, where $\iso(Z_X)$ is the set of isolated
points. There are equivariant ucp maps
\[
  \ell^\infty X\xrightarrow{\ P\ } C(Z_X)
       \xrightarrow{\ J\ }\ell^\infty X,\qquad PJ=\id_{C(Z_X)} .
\]
For any such pair we have $P(c_0X)|_{Z_X'}=0$. Consequently
\begin{equation}\label{derivedimp}
 \BA\ \Longrightarrow\ \G\curvearrowright Z_X'\text{ is amenable}.
\end{equation}
The converse holds if $J(1_{\{z\}})\in c_0X$ for every isolated $z$.
In particular it holds if $Z_X$ has no isolated points, or if there
is a compatible realization $j$ for which $j(1_{\{z\}})$ has finite
rank for every isolated $z$.
\end{prop}
\begin{proof}
Commutativity and the realization as an operator system in
$\ell^\infty X$ are due to Bearden and Kalantar~\cite[Example~3.9]{BK}.
Explicitly, let $R:\B(\ell^2X)\to B_{\pi_X}$ be a minimal equivariant
projection, $i$ the inclusion of its range and $M$ the multiplication
representation. The diagonal expectation $E$ satisfies
\[
 E(\pi_X(s)T\pi_X(s)^*)(x)=E(T)(s^{-1}x).
\]
Thus $P=RM$ and $J=Ei$ are equivariant ucp maps. Rigidity gives
$PJ=\id$.

Fix $x\in X$ and $z\in Z_X$. Put $a=P(1_{\{x\}})(z)$. For $f\geq0$ in
$C(Z_X)$ we have $Jf\geq Jf(x)1_{\{x\}}$. Applying $\delta_z P$
gives, when $a>0$,
\[
        \delta_z=\delta_z PJ\ \geq\ a\,\delta_xJ
\]
as positive functionals on $C(Z_X)$. Since $\delta_z$ is pure,
$\delta_xJ=\delta_z$. Thus the open set where $P(1_{\{x\}})$ is
strictly positive consists of at most one point. This proves the
assertion about $c_0X$. When $Z_X'$ is nonempty we obtain an
equivariant ucp map
\begin{equation}\label{mapforward}
     C(\ba X)\longrightarrow C(Z_X'),\qquad
                   [f]\longmapsto P(f)|_{Z_X'} .
\end{equation}
It gives \eqref{derivedimp} by~\cite[Lemma~4.4]{KK}. We regard the action on the empty
space as amenable.

The kernel of restriction to $Z_X'$ is $c_0(\iso(Z_X))$, since a
compact subset of the open discrete part is finite. Under the
hypothesis on $J$, composition with restriction to $\ba X$ therefore
induces an equivariant ucp map $C(Z_X')\to C(\ba X)$. This gives the
converse. In the last assertion take $J=Ej$. Again $PJ=\id$ by
rigidity, and the diagonal of a compact operator vanishes at infinity.
\end{proof}

\begin{rem}\label{atomessential}
There is a useful interpretation for a given realization. Then
\[
  q_X(j(C(Z_X)))\simeq C(Z_X\setminus U_j),\qquad
  U_j=\{z\in\iso(Z_X):\operatorname{rank}j(1_{\{z\}})<\infty\}.
\]
Indeed if $j(f)$ is compact, on every open set $\{|f|>\varepsilon\}$
the functions supported there act on a finite-dimensional spectral
subspace of $|j(f)|$. Faithfulness forces this open set to be finite,
with finite-rank point projections. The converse follows by norm
approximation. For a diagonal realization given by a
finite-to-one map of $X$ onto the isolated points we thus obtain $C(Z_X')$. The latter should be
distinguished from $B_{\sigma_\rho}$, which under $\TX$ is always
$C(\fur\G)$ by \cite[Theorem~3.20]{BK}.
\end{rem}

\subsection{A comparison using stabilizers at infinity}
There is also a natural representation associated with the stabilizers
of the points of the remainder. For $\omega\in\ba X$ write
$\G_\omega$ for its stabilizer and put
\[
  \pi_\partial=\bigoplus_{\omega\in\ba X}\lambda_{\G/\G_\omega}.
\]
The following proposition compares this direct sum with the Calkin representation.
\begin{prop}\label{infrep}
One has $\pi_\partial\prec\sigma_\rho$, and
\[
 \FH_{\pi_\partial}\quad\Longleftrightarrow\quad
          \G\text{ is exact and }\HA .
\]
If $X$ has property~A then $\pi_\partial$ and $\sigma_\rho$ are weakly
equivalent. In particular $B_{\sigma_\rho}$ is commutative in this case
and is equivariantly isomorphic to $B_{\pi_\partial}$.
\end{prop}
\begin{proof}
For $\omega\in\ba X$ the state
\[
  T\longmapsto\lim_{x\to\omega}\langle T\delta_x,\delta_x\rangle
\]
vanishes on the compact operators. On $\pi_X(s)$ it takes the value
$1_{\G_\omega}(s)$ by the fixed point criterion of Section~\ref{sectBA}.
Its GNS representation on $Q_X$ is therefore the quasi-regular
representation of $\G/\G_\omega$. This gives weak containment.
Theorem~\ref{fhcriterion} and the stabilizer criterion for temperedness
give the displayed equivalence. The description in~\cite[Example~3.9]{BK} applies to any discrete
set, in particular to the disjoint union of the coset spaces defining
$\pi_\partial$.

Suppose that $T\in A_X$ and that $q_X(T)$ is killed by all these
representations. Applying the states to $T^*T$ gives
$\|T\delta_x\|\to0$ at infinity. Thus $T$ is a ghost in $D_X$.
By property~A it is compact~\cite[Theorem~1.3]{RW}. For the possibly
disconnected Schreier coarse structure, use directly the finite
propagation Schur multipliers in~\cite[proof of Theorem~4.2]{Sako}.
They approximate $T$ in norm and each image is compact, being a
finite sum of permutation unitaries times diagonals in $c_0X$.
It follows that $q_X(T)=0$. This gives weak equivalence, and the
assertion about the boundaries follows from~\cite[Corollary~3.18]{BK}.
\end{proof}

This proves Theorem~B apart from the converse in \eqref{derivedimp}
for transitive actions satisfying $\TX$. We prove it in the next section.

\section{Quasi-regular representations}\label{finite}

\subsection{Property A under finite covers}
In an extended metric space $V$, a set $E\subset V\times V$ is
\emph{controlled} if some $R<\infty$ satisfies $d_V(v,v')\le R$
for all $(v,v')\in E$. A map $p:V\to W$ is \emph{bornologous} if
$(p\times p)(E)$ is controlled for every such $E$. We say that
$p$ has uniformly finite fibres if $\sup_{w\in W}|p^{-1}(w)|<\infty$.

\begin{lem}\label{pull}
Let $p:V\to W$ be bornologous with uniformly finite fibres between
discrete spaces of bounded geometry. If $W$ has property A, so does $V$.
For the $m$-to-one quotient $p:\G/H\to\G/L$ with $[L:H]=m<\infty$,
the two Schreier spaces have property A simultaneously.
\end{lem}
The first assertion is due to Braga, Farah and Vignati
\cite[Remark~5.4]{BFV2}, see also~\cite[proof of Corollary~1.3(2)]{BFV}.
For the other direction apply Braga~\cite[Corollary~3.7(2)]{Braga}.
Indeed $p$ is a uniformly finite-to-one coarse quotient since
$p(B_R(x))=B_R(p(x))$ for every $R$ by the definition of the Schreier
metrics using the same length on $\G$.

\subsection{Rigid coefficients}
A subgroup $L\le\G$ has the \emph{spectral gap property} if the
$L$-action on $\ell^2(\G/L\setminus\{L\})$ has no almost invariant unit
vectors~\cite[Def.\ 4.1]{BeK}. Equivalently the only $L$-invariant mean
on $\ell^\infty(\G/L)$ is evaluation at $L$. This is the usual equivalence
between amenability of a set action and weak containment of the trivial
representation, applied to the complement of the fixed point.

The abstract identification of the two boundaries for $H$ of
finite index in $L$ follows from Bearden and Kalantar
\cite[Lemma~7.3]{BK}. For $H=L$, the tightness assertion below is
Hartman and Kalantar's theorem~\cite[Theorem~3.9]{HK}. We need
the concrete realization on the cover and the nuclearity of the
algebra it generates together with $A_X$.

\begin{thm}\label{finitetheorem}
Let $H\le L\le\G$ with $[L:H]<\infty$ and $L$ having the spectral gap property.
Put $X=\G/H$, $Y=\G/L$, and let $p:X\to Y$ be the quotient map.
Then $p^*\ell^\infty Y$ realizes $B_{\pi_X}$, uniquely even among
equivariant ucp maps from $\ell^\infty Y$ to $\B(\ell^2X)$. In particular
\[
  B=C^*(A_X,p^*\ell^\infty Y)=\BB_{\pi_X}
\]
embeds in $I(A_X)$ over $A_X$. Nuclearity of $B$ is equivalent to
exactness of $A_X$ and to Schreier property A of either $X$ or $Y$.
\end{thm}

\begin{proof}
Let $m=[L:H]$. For an equivariant ucp map
$\Psi:\ell^\infty Y\to\B(\ell^2X)$ the vector state at $\delta_H$
is $H$-invariant. Its average over $L/H$ is evaluation at $L$ by
spectral gap. Since evaluation at $L$ is an extreme state, the
original state also equals evaluation at $L$. Hence
\[
       \langle\Psi(f)\delta_x,\delta_x\rangle=f(p(x)),\qquad x\in X.
\]
As in~\cite[Theorem~3.9]{HK}, these equalities on characteristic
functions force $\Psi=p^*$, since a positive contraction with
diagonal entries in $\{0,1\}$ is diagonal.
The map
\[
 T\longmapsto p^*\left(y\mapsto m^{-1}
        \sum_{p(x)=y}\langle T\delta_x,\delta_x\rangle\right)
\]
is an equivariant ucp projection. Apply Lemma~\ref{rigid}.

If $B$ is nuclear, $A_X$ is exact as a subalgebra. Conversely exactness
gives property A of $X$ by Proposition~\ref{roe}. We show nuclearity of
$B$ by passing to a regular finite cover. Put $K=\bigcap_{l\in L}lHl^{-1}$,
the kernel of the $L$-action on $L/H$. It has finite index in $L$.
Write $Z=\G/K$, with quotient maps $r:Z\to X$ and $v=p r:Z\to Y$.
By Lemma~\ref{pull}, $Z$ has property A and hence $D_Z$ is nuclear.

Right translations by $L/K$ on $Z$ commute with $\G$. They normalize
$D_Z$, and their fixed point algebra is
\begin{equation}\label{invariants}
              D_Z^{L/K}=C^*(\pi_Z(\G),v^*\ell^\infty Y).
\end{equation}
Indeed, averaging a finite sum of diagonal multiples of $\pi_Z(s)$
over $L/K$ averages just the coefficients. This average is a conditional
expectation, so the fixed point algebra is nuclear by composition with
completely positive finite-dimensional approximations of $D_Z$.
The isometry
\[
     \ell^2X\longrightarrow\ell^2 Z,\qquad
     \delta_x\longmapsto [H:K]^{-1/2}\sum_{r(z)=x}\delta_z
\]
has reducing range for both types of generators in \eqref{invariants}.
Restriction gives a $*$-surjection onto $B$. Thus $B$ is nuclear.
Lemma~\ref{pull} proves the assertion for $Y$.
\end{proof}

\subsection{The injective envelope and the commensurator}
We now compare the algebra of Theorem~\ref{finitetheorem} with
the one obtained from the full permutation diagonal.

\begin{prop}\label{blocks}
Under the hypotheses of Theorem~\ref{finitetheorem}, $D_X$ embeds in
$I(A_X)$ over $A_X$ if and only if $H=L$. In this case
$\K(\ell^2X)\subset A_X$.
\end{prop}
\begin{proof}
If $H=L$, then $\K(\ell^2X)\subset A_X$ by Bekka and Kalantar
\cite[Theorem~4.3(i)]{BeK} applied to the trivial representation of $H$.
If $[L:H]>1$, functions constant on the fibres form a nonzero proper
reducing subspace of $\ell^2X$ for $A_X$. Hence $A_X$ cannot contain
all compact operators. Apply Proposition~\ref{fullD}.
\end{proof}

\begin{lem}\label{periodic}
For any $\G$-set $X$ satisfying $\TX$ and any non-amenable $V\le\G$,
the union of the finite $V$-orbits is finite. The action of $V$ on its
complement has spectral gap.
\end{lem}
\begin{proof}
Infinitely many finite orbits would yield an orthonormal sequence of
invariant unit vectors. On the union of infinite orbits there is no
nonzero invariant vector. A sequence of almost invariant unit vectors
there would converge weakly to zero since all weak cluster points are
invariant. In either case a limit state annihilating the compacts gives
$1_V\prec\lambda_V$ as in Proposition~\ref{chain}. Countability permits
the use of sequences for almost invariance.
\end{proof}

\begin{proof}[Proof of Theorem C]
Apply Lemma~\ref{periodic} to $H$. The points of $X$ in finite $H$-orbits
are the cosets $gH$ such that $HgH$ is a finite union of left cosets of
$H$. If $HgH=\bigcup_i g_i H$ and $HhH=\bigcup_j h_j H$
are finite unions, then $HghH\subset\bigcup_{i,j}g_i h_j H$. Hence all $g^nH$ with $n\ge1$ are in
finite orbits, so two coincide and $g^k\in H$ for some $k\ge1$. It follows
that $Hg^{-1}H$ is also a finite union of left cosets. Thus the set of
periodic points is exactly $L/H$ for $L=\Comm_\G(H)$, and $[L:H]$
is finite.

The complement of $L/H$ in $X$ has $H$-spectral gap by the same lemma.
Lifting normalized constant vectors on the fibres of $p:X\to Y$ embeds
$\ell^2(Y\setminus\{L\})$ equivariantly for $L$ in that complement's
$\ell^2$-space. Hence $L$ has the spectral gap property. Apply
Theorem~\ref{finitetheorem} and Proposition~\ref{blocks}.
The isolated points of $\beta Y$ are exactly $Y$, and $L$ is the
non-amenable stabilizer of the point $L$. Thus the action on $\beta Y$
is not amenable. The projection of each isolated point has rank
$[L:H]$. Proposition~\ref{derived} gives the equivalence of (1) and
(2). Theorem~A and Theorem~\ref{finitetheorem} give the other
equivalences. More explicitly, on the coefficient algebra the Calkin
quotient is restriction to $\ba Y$ followed by pullback along
$\ba X\to\ba Y$. Averaging on the finite fibres gives a ucp map
in the reverse direction.
\end{proof}

\begin{proof}[Conclusion of the proof of Theorem B]
Suppose $X=\G/H$ satisfies $\TX$. For non-amenable $H$ we have just
proved the assertion. If $H$ is amenable then $Z_X=\fur\G$. When
$\G$ is non-amenable this space has no isolated points. Indeed a
minimal compact space with an isolated point is finite, and a finite
strongly proximal space is a singleton. The Furstenberg boundary is
a singleton exactly for amenable groups~\cite{KK}. Apply
Proposition~\ref{derived}. For amenable $\G$ every action in question
is amenable, including the action on the empty derived set.
\end{proof}

\begin{cor}\label{twoactions}
For every countably infinite transitive $\G$-set $X$ one has
\[
  \BA\quad\Longleftrightarrow\quad
  \FH_{\sigma_\rho}\ \text{and }\G\curvearrowright Z_X'
                           \text{ is amenable}.
\]
In particular, under $\FH_{\sigma_\rho}$, amenability on $Z_X'$ is
equivalent to $(\mathrm L)$ and to exactness of $A_X$.
Equivalently, $\BA$ holds if and only if both algebras
\[
           B_{\sigma_\rho}\rtimes_r\G
                 \qquad\text{and}\qquad C(Z_X')\rtimes_r\G
\]
are nuclear.
\end{cor}
\begin{proof}
By Proposition~\ref{fhcomparison}, $\FH_{\sigma_\rho}$ entails
$\TX$. Apply Theorem~B and \eqref{introlift}. For the crossed products
use Theorem~\ref{fhcriterion} and the nuclearity criterion for compact
actions~\cite[Examples~4.4(2)--(3) and Theorems~5.3 and~5.8]{AD02},
with $C(\varnothing)=0$.
\end{proof}

\subsection{Equivalence with nuclearity on homogeneous spaces}
\begin{thm}\label{homogeneous}
Let $X=\G/H$ be infinite.
\begin{enumerate}
\item For any compatible $j$, \eqref{mainN} holds. In particular, under
$\HA$, $\Nuc_{\pi_X,j}$ and $\BA$ are equivalent.
\item For non-amenable $H$, \eqref{mainE} holds. Under $\HA$, existence of
a $j$ with $\Nuc_{\pi_X,j}$ already implies uniqueness of the realization
and $\Env_{\pi_X,j}$.
\item Suppose the stabilizer $H$ is amenable. Then $\BA$ is equivalent
to exactness of $\G$. For each compatible realization $j$ it is also
equivalent to $\Nuc_{\pi_X,j}$. If $\lambda_\G\prec\pi_X$, one may
replace $\Nuc_{\pi_X,j}$ by $\Env_{\pi_X,j}$.
\end{enumerate}
\end{thm}
\begin{proof}
For every action, $\Nuc_{\pi_X,j}$ implies exactness of the subalgebra
$A_X$, hence (A). Adding $\HA$ therefore gives $\BA$. Conversely $\BA$
gives $\HA$ and $\TX$. For non-amenable $H$ the conclusions follow from
Theorem~C. The implications $\BA\Rightarrow\TX\Rightarrow\HA$ give
the second equivalence in \eqref{mainN}. For amenable $H$,
Proposition~\ref{fhcomparison} gives
$\BA\Leftrightarrow\FH_{\pi_X}\Leftrightarrow\text{exactness of }\G$.
Theorem~\ref{fhcriterion} now gives $\Nuc_{\pi_X,j}$ for every
compatible $j$. Since $\pi_X\prec\lambda_\G$ by amenability of $H$,
the additional weak containment in (3) gives weak equivalence.
Apply Proposition~\ref{tempered}(1).
\end{proof}

\begin{cor}\label{ozhom}
Let $X=\G/H$ be infinite with $H$ non-amenable, and suppose that the
pointwise stabilizer of every infinite subset of $X$ is amenable.
The following conditions are equivalent.
\begin{enumerate}
\item The action on $\ba X$ is amenable.
\item $A_X$ is exact.
\item There exists a nuclear $C^*$-algebra $N$ with $A_X\subset N\subset I(A_X)$.
\item There exists a compatible $j$ for which $\Env_{\pi_X,j}$ holds.
\item $\FH_{\sigma_\rho}$ holds and the action on $Z_X'$ is amenable.
\end{enumerate}
In this case the realization in (4) is unique.
\end{cor}
\begin{proof}
By Proposition~\ref{roe} and Theorem~A, (1) and (2) are equivalent.
We have (1)$\Rightarrow$(4) by Theorem~C and (4)$\Rightarrow$(3) by
definition. Finally (3) implies (2) by permanence of exactness under
passing to subalgebras. Apply Corollary~\ref{twoactions} for (5).
\end{proof}

The argument for amenable stabilizers in Theorem~\ref{homogeneous}(3)
works for any number of
orbits with amenable stabilizers, by taking direct sums. If a subgroup $H$
fixes a point $z\in\fur\G$, the map $gH\mapsto gz$ gives a compatible
diagonal realization in (3), faithful by minimality. This applies to
subgroups of the amenable radical, which acts trivially on $\fur\G$
\cite{BKKO}. The regular representation is the case $H=\{e\}$.

For a homogeneous space $X=\G/H$, Bekka and Kalantar
\cite[Corollary~3.4(i)]{BeK} give $\lambda_\G\prec\pi_X$ whenever
$\{e\}$ lies in the closure of the conjugacy class of $H$ in the
space of subgroups. Equivalently, for each finite
$F\subset\G\setminus\{e\}$ there is a point moved by every element
of $F$. For general $X$ this last condition still suffices, since
the corresponding vector states approximate the regular trace on
$\C[\G]$.
For homogeneous $X$ satisfying this test and $\BA$, one obtains $\Env$ for every compatible $j$,
for both $\pi_X$ and the Calkin representation. Existence on the original
Hilbert space still requires attention in the amenable case.

\subsection{Changing the representation of the group algebra}
Even when the group images are canonically isomorphic, changing the
Hilbert space can affect the inclusion we are considering. The following
observation will be useful in comparing two realizations.

\begin{prop}\label{compare}
Suppose $\pi$ and $\sigma$ are weakly equivalent and $j_0$ is a
compatible realization of $B_\pi$ which is the unique equivariant
ucp map from $B_\pi$ to $\B(\HH_\pi)$. Identify $B_\sigma$ with
$B_\pi$ equivariantly. For any compatible realization $j$ for $\sigma$
there is a surjective $*$-homomorphism
\[
 R_j:\BB_{\sigma,j}\longrightarrow\BB_{\pi,j_0},\qquad
 R_j(\sigma(s))=\pi(s),\quad R_j(j(b))=j_0(b).
\]
Then $\BB_{\sigma,j}$ embeds in $I(A_\sigma)$ over $A_\sigma$ if
and only if $R_j$ is injective.
\end{prop}
\begin{proof}
Identify the boundaries by~\cite[Corollary~3.18]{BK}. By
Arveson's extension theorem~\cite{Arv}, the isomorphism
$A_\sigma\to A_\pi$ extends to a ucp map
$\Psi:\B(\HH_\sigma)\to\B(\HH_\pi)$. It is equivariant by the
multiplicative-domain theorem.
Then $\Psi j=j_0$ by uniqueness. Both $A_\sigma$ and $j(B_\sigma)$
are therefore in the multiplicative domain of $\Psi$. Restriction
gives $R_j$. It is faithful on $A_\sigma$, so that essentiality
implies injectivity. Conversely, if $R_j$ is an isomorphism the
conclusion follows from Lemma~\ref{rigid} for $j_0$.
\end{proof}

\begin{cor}\label{changing}
Let $X=\G/H$ be infinite with $H$ non-amenable and assume $\TX$.
For any $\sigma$ weakly equivalent to $\pi_X$ and any compatible $j$,
\[
  \Env_{\sigma,j}\quad\Longleftrightarrow\quad
      \BA\ \text{and } R_j\text{ is injective},
\]
where $j_0$ is the realization of Theorem~C.
\end{cor}
\begin{proof}
Apply Proposition~\ref{compare} and Theorem~C. In particular nuclearity
of $\BB_{\sigma,j}$ implies that of its quotient $\BB_{\pi_X,j_0}$.
\end{proof}

\section{Actions with several orbits}\label{many}

We describe the representation boundary when $\TX$ holds and some point
stabilizer is non-amenable. We first isolate the possible obstruction to
nuclearity when the coefficient algebra is $\ell^\infty Y$.

\subsection{Stabilizer algebras as corners}
\begin{lem}\label{atomic}
Let $Y$ be a nonempty countable $\G$-set with amenable action on
$\ba Y$ (allowing the empty remainder). Let $j:\ell^\infty Y\to\B(\HH)$
be a unital $*$-embedding equivariant for a representation $\sigma$ on
$\HH$. Put $p_y=j(1_{\{y\}})$ and let $\tau_y$ be the representation
of $\G_y$ on $p_y\HH$ given by restriction of $\sigma$.
Then $C=C^*(j(\ell^\infty Y),A_\sigma)$ is nuclear if and only if
$A_{\tau_y}$ is nuclear for one $y$ in each orbit.
\end{lem}
\begin{proof}
Compression of the dense span of the products $\sigma_s j(f)$ gives
$p_y C p_y\simeq A_{\tau_y}$. This proves necessity. The ideal generated
by $j(c_0Y)$ is the $c_0$-sum over orbits $O$ of the ideals generated by
$p_y$, $y\in O$. Indeed $p_yCp_z=0$ for vertices in different orbits.
By the discrete transitive case of Green's imprimitivity theorem
\cite{Green}, the ideal for $O$ is
$\K(\ell^2 O)\otimes_{\min} A_{\tau_y}$.
Indeed the representation of the stabilizer on the base fibre is
$\tau_y$, and the translates of that fibre span the subspace generated
by $j(c_0 O)$. The quotient
by the sum of the ideals is a quotient of $C(\ba Y)\rtimes\G$
by covariance, or zero if $Y$ is finite. It is nuclear by amenability.
Nuclearity of the corners thus suffices by permanence under extensions.
No normality of $j$ on $\ell^\infty Y$ is needed.
\end{proof}

\subsection{Maximal classes of stabilizers}
For subgroups $V,W\le\G$ write $V\preceq W$ when $[V:V\cap W]<\infty$.
This is a preorder, called virtual inclusion. Mutual virtual inclusion
is commensurability. Order the commensurability classes of non-amenable
point stabilizers in $X$ by this relation. Take one representative $V_i$
of each $\G$-conjugacy orbit of maximal classes and put
\begin{equation}\label{maxY}
             L_i=\Comm_\G(V_i),\qquad Y=\bigsqcup_i\G/L_i .
\end{equation}
Equivalently, $Y$ is the set of maximal classes with the conjugation
action. The following theorem includes the existence of these classes.

\begin{thm}\label{maximal}
Suppose $\TX$ holds and some point stabilizer in $X$ is non-amenable.
Then $Y\ne\varnothing$, every $[L_i:V_i]$ is finite, and
$B_{\pi_X}\simeq\ell^\infty Y$ equivariantly as an abstract $C^*$-algebra.
For any compatible $j$ one has
\begin{equation}\label{cornereq}
 \Nuc_{\pi_X,j}
 \quad\Longleftrightarrow\quad
 \BA\ \text{and } A_{\tau_y}\text{ is nuclear for every }y\in Y,
\end{equation}
with $\tau_y$ as in Lemma~\ref{atomic}. In particular, finite rank of
each $p_y$ suffices for equivalence of $\Nuc_{\pi_X,j}$ and $\BA$.
\end{thm}
\begin{proof}
For a non-amenable stabilizer $V$, the points $x$ with $V\preceq\G_x$
are exactly the points in finite $V$-orbits. There are finitely many by
Lemma~\ref{periodic}. This proves that every class lies below a maximal
one. Points with stabilizer $V_i$ can be chosen in distinct orbits
$X_i\simeq\G/V_i$. Finiteness of $[L_i:V_i]$ follows since all points
of $L_i/V_i$ belong to finite $V_i$-orbits in $X_i$.
Write $X'=\bigsqcup_i X_i\subset X$ and let $p:X'\to Y$ be the
equivariant finite-to-one quotient.

The only point of $Y$ in a finite $V_i$-orbit is the base point $y_i$
in $\G/L_i$. Indeed $V_i\preceq gL_k g^{-1}$ gives
$V_i\preceq gV_k g^{-1}$ and maximality gives commensurability.
Thus $k=i$ and $g\in L_i$. Lifting by normalized constants on the
finite fibres embeds $\ell^2(Y\setminus\{y_i\})$ as a $V_i$-subrepresentation
of the space of infinite $V_i$-orbits in $X$. Lemma~\ref{periodic}
gives spectral gap there. Hence the only $V_i$-invariant mean on $Y$
is evaluation at $y_i$. In particular $\ell^\infty Y$ is equivariantly
rigid, by testing at the base points and translating.

We construct equivariant ucp maps in both directions between
$\ell^\infty Y$ and $\B(\ell^2X)$. For the map into the latter, take
diagonal values on $X$. On $X'$ use pullback along $p$. At a representative
$x$ of each remaining orbit choose a $\G_x$-invariant mean on $Y$ and
translate. Such a mean exists by amenability of $\G_x$ or by the presence
of a finite $\G_x$-orbit in $Y$, since a maximal class dominates
$[\G_x]$ in the non-amenable case. For the map back, take diagonal
entries on $X'$ and average on each fibre. Composing the first map with
a minimal projection and restricting the second to its range gives maps
between $B_{\pi_X}$ and $\ell^\infty Y$. Both composites are identities
by rigidity, so these maps are inverse complete order isomorphisms,
hence $*$-isomorphisms for the respective products.

If $\Nuc_{\pi_X,j}$ holds, exactness of $A_X$ and $\TX$ give $\BA$.
Under $\BA$ the action on $\ba Y$ is amenable by
Proposition~\ref{derived}, since $Z_X'=\ba Y$ (possibly empty).
Now apply Lemma~\ref{atomic}.
\end{proof}

\begin{cor}\label{allmax}
Under $\TX$, suppose all point stabilizers are non-amenable and their
classes are maximal. Then there is a unique compatible realization.
One has
\[
 \BA\quad\Longleftrightarrow\quad
 \G\curvearrowright Z_X'\text{ is amenable}\quad\Longleftrightarrow\quad
 \Nuc_{\pi_X}\quad\Longleftrightarrow\quad\Env_{\pi_X}.
\]
\end{cor}
\begin{proof}
Map $X$ to $Y$ by $x\mapsto[\G_x]$. Each fibre is finite by
Lemma~\ref{periodic}, since the representative of that class has a
finite orbit through each point in the fibre. For any $x$, the
argument for $V_i$ in Theorem~\ref{maximal} applies to $\G_x$ itself.
Hence every equivariant ucp map into $\B(\ell^2X)$ has diagonal
evaluation at $[\G_x]$. Testing characteristic functions as in
Theorem~\ref{finitetheorem} gives tightness of the pullback.
All point projections have finite rank. Apply Lemma~\ref{rigid},
Proposition~\ref{derived} and Theorem~\ref{maximal}.
\end{proof}

More generally, an equivariant map $X\to\beta Y$ with dense image gives
a compatible diagonal realization. Assigning to each orbit representative
a point fixed by its stabilizer suffices here, since the values on $X'$
are forced and cover $Y$. The atomic fibres at points of $Y$ may then
be infinite. Section~\ref{twoorbits} shows that the corner condition
in~\eqref{cornereq} cannot be dropped.

\begin{cor}\label{weakeq}
Under the assumptions of Theorem~\ref{maximal}, let $\sigma$ be weakly
equivalent to $\pi_X$. Then $B_\sigma\simeq\ell^\infty Y$ and
\eqref{cornereq} holds with $\Nuc_{\sigma,j}$ and the corners for
$\sigma,j$.
\end{cor}
\begin{proof}
The identification of the boundaries follows from
\cite[Corollary~3.18]{BK}. Exactness of the group
images is simultaneous, so the proof of \eqref{cornereq} applies
unchanged.
\end{proof}

\subsection{A second orbit can prevent nuclearity}\label{twoorbits}
\begin{ex}\label{mix}
Put $\G=F_3=L*\mathbb Z$ with $L=F_2$, $Y=\G/L$ and
$X=Y\sqcup\G$, with left translation on the second orbit. Both orbits
have amenable remainder by Corollary~\ref{hyper} and exactness of
$\G$. The same holds for $X$ since this is a finite disjoint union.
The point stabilizers on $Y$ are conjugates of the malnormal
subgroup $L$. By Theorem~\ref{maximal} the representation boundary
is $\ell^\infty Y$.
Realize it by the identity on $Y$ and pullback along $g\mapsto gL$ on
the free orbit. The base projection has fibre $\C\oplus\ell^2L$ and
the stabilizer acts there by $1_L\oplus\lambda_L$.
Its algebra maps onto the nonnuclear $\red(L)$. Thus
$\BB_{\pi_X,j}$ is nonnuclear by Lemma~\ref{atomic}.

There is also a realization satisfying $\Env$ for this same $X$.
On the second orbit use $g\mapsto gz$ for $z\in\ba Y$.
To verify the inclusion, first observe that $q_Y(D_Y)$ is the full
crossed product $C(\ba Y)\rtimes\G$. Indeed the action on $\ba Y$ is
free by malnormality of $L$ and the fixed-ultrafilter criterion.
Amenability identifies the full and reduced products. The canonical
map is injective on the coefficients, hence faithful by the
intersection property for topologically free actions~\cite{AS}.
The second-orbit covariant pair therefore factors through $q_Y(D_Y)$.
The resulting algebra on the two orbits is the graph of a
$*$-homomorphism from $D_Y$ to $\B(\ell^2\G)$. Projection onto the
first orbit identifies the inclusion of the group algebra with
$A_Y\subset D_Y$, for which $\Env$ holds. In particular, projection
onto the first orbit is faithful on $A_X$ for either realization.
For the first realization the generated algebra is nonnuclear
and maps onto the nuclear algebra $D_Y$, so the projection has
nonzero kernel there. Proposition~\ref{compare}
shows that the first inclusion fails to be essential. Thus nuclearity
itself can depend on the realization once the action has two orbits.

Here $Z_X'=\ba Y$ has amenable action. For the first realization the
coefficient spectrum after passage to the Calkin algebra is still
$\beta Y$, since every point projection has infinite rank. For the
second it is exactly $\ba Y$, by Remark~\ref{atomessential}. Thus
passing to non-isolated points is intrinsic to $Z_X$, whereas killing
the compact coefficients can depend on $j$.
\end{ex}

\section{Corollaries for transitive actions}\label{apps}

\subsection{Normal subgroups}
\begin{cor}\label{normals}
Let $H\lhd\G$ and let $\Lambda=\G/H$ be infinite. For $X=\G/H$
there exist compatible realizations, and for each such $j$,
\[
        \Nuc_{\pi_X,j}\quad\Longleftrightarrow\quad\Env_{\pi_X,j}
            \quad\Longleftrightarrow\quad \Lambda\text{ is exact}.
\]
We have $\TX$ if and only if $H$ is amenable. Moreover
\[
  \FH_{\pi_X}\quad\Longleftrightarrow\quad\BA\quad
  \Longleftrightarrow\quad\FH_{\sigma_\rho}\quad
  \Longleftrightarrow\quad H\text{ is amenable and }\Lambda\text{ is exact}.
\]
\end{cor}
\begin{proof}
Here $\pi_X$ is the regular representation of $\Lambda$ pulled back
to $\G$, and $B_{\pi_X}=C(\fur\Lambda)$ by Bearden and Kalantar
\cite[Proposition~7.2]{BK}. Evaluation along an orbit gives a compatible realization. The first
assertion follows from Proposition~\ref{tempered}(1) applied to
$\Lambda$ and from $A_X=\red(\Lambda)$. As $H$ fixes all of $X$, $\TX$ implies
amenability of $H$ by Proposition~\ref{chain}. The converse follows
from~\cite[Corollary~2.3]{BeK}.
Now apply Theorem~A, Theorem~B and the equivalence of exactness of
$A_X$ with that of $\Lambda$. Indeed in this case
$\TX\Leftrightarrow\pi_X\prec\lambda_\G$, so the two FH conditions
coincide.
\end{proof}

For instance, take $\G=F_2\times F_2$ and $H$ the second factor.
The same representation can be used for $Q_X$ since $\red(F_2)$
contains no nonzero compact operator in its regular representation.
Then $(\mathrm{L})$ and $\Env_{\sigma_\rho,j}$ hold for this choice
of $\rho$ and any compatible $j$, while $\HA$ fails. This shows
the need for $\HA$ in Theorem~\ref{calkLift}.

\subsection{Vertex stabilizers of actions on trees}
We give an application of Proposition~\ref{coefficient} in which the
lift is obtained from the construction of Julg and Valette~\cite{JV}.
No local finiteness of the tree is needed.

\begin{cor}\label{onTrees}
Let $\G$ act on a simplicial tree with amenable edge stabilizers.
Let $X=\G o\simeq\G/H$ be an infinite orbit of vertices. Then
$q_X\pi_X\prec\lambda_\G$ and
\[
        \BA\quad\Longleftrightarrow\quad A_X\text{ is exact}
             \quad\Longleftrightarrow\quad \G\text{ is exact}.
\]
If $H$ is non-amenable, the diagonal uniquely realizes $B_{\pi_X}$,
$\K(\ell^2X)\subset A_X$ and $\BB_{\pi_X}=D_X$ embeds over $A_X$ in
$I(A_X)$. Its nuclearity is equivalent to exactness of $\G$. In this
case of a non-amenable stabilizer the action on $Z_X$ is not amenable,
whereas amenability on $Z_X'$ and $\FH_{\sigma_\rho}$ are both
equivalent to exactness of $\G$.
\end{cor}
\begin{proof}
Replacing the tree by the subtree spanned by $X$, we may assume it
is countable. Write $Y$ for the oriented edges. All point stabilizers
in $Y$ are amenable, so $\pi_Y\prec\lambda_\G$ by~\cite[Corollary~2.3]{BeK}.
For $x\ne o$ let $e_x$ be the last oriented edge on the segment from
$o$ to $x$. Define $V:\ell^2X\to\ell^2Y$ by
$V\delta_x=\delta_{e_x}$ for $x\ne o$ and $V\delta_o=0$.
These edges have distinct terminal vertices, so $V^*V=1-P_o$,
where $P_o$ projects onto $\C\delta_o$. For $s\in\G$ one has
\[
              s e_x=e_{sx}\qquad\text{whenever }sx\notin[o,so].
\]
Indeed the segments from $o$ and $so$ to $sx$ have a common last
edge in this case. Thus $V^*\pi_Y(s)V-\pi_X(s)$ has finite rank.
Write $\tau$ for the canonical trace of $\red(\G)$ and use the same
notation $\pi_Y$ for the representation of $\red(\G)$. The map
\[
        a\longmapsto V^*\pi_Y(a)V+\tau(a)P_o
\]
is ucp and agrees with $\pi_X$ on group elements modulo finite rank.
Taking the quotient gives $\TX$. If $\G$ is exact, apply
Proposition~\ref{coefficient}. The converse follows from amenability
on the nonempty compact space $\ba X$, and the equivalence with
exactness of $A_X$ follows from Theorem~A.

If $g\notin H$, then $H\cap gHg^{-1}$ fixes the segment $[o,go]$
pointwise and hence is amenable. When $H$ is non-amenable it follows
that $\Comm_\G(H)=H$~\cite[Remark~4.10]{BeK}. Apply Theorem~C and Proposition~\ref{fullD}.
The statements concerning the two actions follow from Theorems B and C.
\end{proof}

\begin{ex}\label{amalgams}
Take $\G=H*_C K$ with $C$ amenable and proper in both factors, or
an HNN extension of $H$ over an amenable subgroup. The Bass--Serre
tree~\cite{Serre} gives Corollary~\ref{onTrees} for $X=\G/H$.
In particular, for a free product $H*K$ with $H$ non-amenable and
$K\ne\{e\}$ we obtain the boundary amenability conclusion for the
full group under exactness, extending the corresponding case of
\cite[Theorem~3.2]{Ba}. Moreover a non-identity element fixes at most
one coset since edge stabilizers are trivial. The vector states at
distinct cosets converge on the group ring to the regular trace and
annihilate the compacts in the limit. Thus $Q_X\simeq\red(\G)$
canonically. If $\G$ is exact, Corollary~\ref{calregular} applies to
the Calkin representation as well.
\end{ex}

\subsection{Cosets of quasiconvex subgroups}\label{quasi}
The following gives, in particular, the conclusion of
\cite[Theorem~3.1]{Ba} for non-amenable stabilizers without a
torsion-freeness assumption, as well as a nuclear embedding.

\begin{cor}\label{hyper}
Let $H$ be an infinite-index non-amenable quasiconvex subgroup of a
word-hyperbolic group $\G$. Then $\G\curvearrowright\ba(\G/H)$ is
amenable. The nuclear algebra $\BB_{\pi_{\G/H}}$ embeds over
$A_{\G/H}$ into its injective envelope. The full diagonal construction
$D_{\G/H}$ does so precisely when $\Comm_\G(H)=H$.
\end{cor}
\begin{proof}
By Kapovich~\cite[Theorem~1.2]{Kap}, the Schreier graph of $\G/H$ is hyperbolic.
Inversion identifies the left action graph with the right action graph
on $H\backslash\G$ for symmetric generators. The graph has bounded
degree, so has property A by Tu~\cite[Prop.\ 8.1]{Tu}. Quasiconvex
subgroups have finite height~\cite{GMRS}. Thus the intersection of the
stabilizers of sufficiently many distinct cosets is finite, which gives
$\HA$. Apply Theorems A and C.
\end{proof}

For example, take $H$ a nonabelian finitely generated infinite-index
subgroup of a finite-rank free group. A free factor $L$ of rank at least
two and any finite-index subgroup $H$ of $L$ in a free product $L*F_1$
give examples with commensurator precisely $L$. Indeed, malnormality
of $L$ excludes all elements outside it.

\begin{ex}\label{basicfree}
Consider $\G=F_3=F_2*\Z$ and $H=F_2$. Here $Z_X=\beta X$,
$Z_X'=\ba X$, and $B_{\sigma_\rho}=C(\fur F_3)$.
By Corollary~\ref{onTrees} applied to the Bass--Serre tree,
$\BA$, $\FH_{\sigma_\rho}$ and $\Env_{\pi_X}$ hold, but
$\FH_{\pi_X}$ fails. In particular \eqref{integrate} is a proper
quotient map for $\pi_X$. In fact it cannot even factor through the
reduced crossed product, since its restriction to the group would
make $\pi_X$ tempered.

The action on $Z_X'$ is amenable but the space is not the Furstenberg
boundary of $F_3$. To see this, choose pairwise disjoint balls
$B(x_n,n)$ in the infinite locally finite Schreier graph, inductively
avoiding the finite neighbourhood of the balls already chosen.
Let $U$ be the union of the even balls. A free ultrafilter limit of
the even centres has its whole orbit in the clopen closure of $U$,
since every fixed word moves each centre a bounded distance.
A limit of the odd centres is outside this closure. Thus the action
on $Z_X'$ is not minimal, while the action on $\fur F_3$ is minimal.
\end{ex}

\subsection{Bi-exactness}
Let $G$ be countably infinite and set $\G=G\times G$, $X=G$,
$(s,t)x=sxt^{-1}$. Then $X=\G/\Delta G$ and $\pi_X(s,t)=\lambda_s\rho_t$,
where $\rho_t\delta_x=\delta_{xt^{-1}}$. With sum length on $\G$ the
Schreier balls are
\[
                B_R^{\lr}(x)=\{axb^{-1}: |a|+|b|\le R\}.
\]
Write $(A)_{\lr}$ for property A of this space. Group $\AO$ will mean
continuity for the minimal tensor norm of the multiplication map
\[
 C^*_\lambda(G)\odot C^*_\rho(G)\longrightarrow\Q(\ell^2G),
                 \qquad a\otimes b\longmapsto q_G(ab).
\]
This convention specifies the two canonical group algebras. It is
equivalent to $\TX$ by the spatial tensor description of $\red(G\times G)$.
Bi-exactness of $G$ is equivalent to amenability of this product action on
$\ba G$~\cite[Prop.\ 15.2.3]{BO}.

Recall that group $\AO$ implies amenability of $C_G(V)$ for every
infinite subgroup $V\le G$ by Skandalis~\cite[Remark~4.6]{Sk},
see also~\cite[Proposition~6.5]{ADnotes}.

\begin{cor}\label{biexact}
The following are equivalent.
\begin{enumerate}
\item $G$ is bi-exact.
\item $(A)_{\lr}$ holds and $C_G(V)$ is amenable for every infinite subgroup
$V\le G$.
\item Group $\AO$ holds and $C^*(\lambda(G),\rho(G))$ is exact.
\item $\FH_{\sigma_\rho}$ holds for the left--right Calkin
representation and the action of $G\times G$ on $Z_X'$ is amenable.
\end{enumerate}
\end{cor}
\begin{proof}
Fix $x_0$ in an infinite subset $S\subset G$. If $(a,b)$ fixes
$x_0$, then $a=x_0 b x_0^{-1}$. With this choice of $a$, the
condition $axb^{-1}=x$ becomes $b(x_0^{-1}x)=(x_0^{-1}x)b$. Thus
\[
 \G_{(S)}=\{(x_0 b x_0^{-1},b): b\in C_G(\langle x_0^{-1}S\rangle)\}.
\]
The group generated by $x_0^{-1}S$ is infinite. Conversely one can use
$S=V$ and $x_0=e$. Apply Theorem A and Corollary~\ref{twoactions}.
\end{proof}

Denote by $\mathrm{FC}(G)$ the normal subgroup of elements with finite
conjugacy class. A group is ICC if this subgroup is trivial.

\begin{cor}\label{fc}
If $G$ is non-amenable and satisfies group $\AO$, then $\mathrm{FC}(G)$
is finite, and for the left--right representation $\pi_X$,
\[
                   B_{\pi_X}\simeq\ell^\infty(G/\mathrm{FC}(G)).
\]
The action of $G\times G$ on the whole spectrum is non-amenable.
The corresponding $\BB_{\pi_X}$ embeds in $I(A_X)$ over $A_X$, and
we have
\[
 G\text{ is bi-exact}\quad\Longleftrightarrow\quad
  G\times G\curvearrowright\ba(G/\mathrm{FC}(G))\text{ is amenable}
       \quad\Longleftrightarrow\quad\Nuc_{\pi_X}.
\]
Under the standing assumption of group $\AO$, $\FH_{\sigma_\rho}$
is equivalent to exactness of $G$.
\end{cor}
\begin{proof}
Group $\AO$ gives $\TX$. The periodic points of the diagonal subgroup are precisely
$\mathrm{FC}(G)$. In the proof of Theorem C they form
$\Comm_\G(\Delta G)/\Delta G$. Equivariance of the quotient of $G$ by
$\mathrm{FC}(G)$ and the description of its base fibre identify its
stabilizer at the identity coset with $\Comm_\G(\Delta G)$. Now apply
Theorem~C and Proposition~\ref{fhcomparison}, using that exactness
of $G$ is equivalent to exactness of $G\times G$~\cite{KW}.
\end{proof}

Thus every non-amenable bi-exact group gives a nuclear intermediate algebra
for the left--right representation. For $G=F_2\times C_2$, where
$C_2$ is the group of order two, the
coefficient functions are constant on the $C_2$-fibres. The full diagonal
in this case fails the envelope criterion of Proposition~\ref{fullD}.

\subsection{The double cover for \texorpdfstring{$\SL_3(\Z)$}{SL(3,Z)}}\label{arithmetic}
Let $\G=\SL_3(\Z)$ and consider the involution $u=\diag(1,-1,-1)$
used in~\cite[Theorem~1.3]{BR}. Its two eigenspaces give
\[
 L=C_\G(u)=
 \{\diag((\det B)^{-1},B):B\in\GL_2(\Z)\},\qquad Y=\G/L .
\]
In particular the conjugacy class of $u$ is $Y$. The subgroup
$H_0=\diag(1,\SL_2(\Z))$ is the kernel of the determinant of the
lower block on $L$, so that $\G/H_0\to Y$ is a double cover.

\begin{prop}\label{sl}
The action on $\ba Y$ is amenable and $L$ has the spectral gap property.
For every finite-index subgroup $H$ of $L$, $\Comm_\G(H)=L$ and
$\G\curvearrowright\ba(\G/H)$ is amenable. For $X=\G/H$ the algebra $\BB_{\pi_X}$ of
Theorem~\ref{finitetheorem} is nuclear and embeds in $I(A_X)$ over $A_X$.
\end{prop}
\begin{proof}
The argument of Bassi and R\u adulescu~\cite[proof of Theorem~1.3]{BR}
gives amenability on the remainder of the conjugacy class of $u$.
The distinction between $L$ and $H_0$ matters here. For $[L:H]<\infty$
the map $\G/H\to Y$ has finite fibres, hence induces an equivariant
map $\ba(\G/H)\to\ba Y$. Pulling back gives the assertion for $H$,
in particular the one for $H_0$ stated in~\cite[Theorem~1.3]{BR}.

Let $\ell=\mathbb Q e_1$ and $\ell^*=\mathbb Q e_1^*$, with $e_1^*$
the first coordinate functional. Then $L$ is the common stabilizer
of $\ell$ and $\ell^*$ for the standard and contragredient actions.
If $g\notin L$, it moves at least one of these two projective points.
Thus $L\cap gLg^{-1}$ fixes two distinct points in the projective
plane or its dual. In either case it is amenable by Bekka and
Kalantar~\cite[Example~5.17]{BeK}. As $L$ contains $H_0$, it
is non-amenable. For instance $1+E_{12}\notin L$, so the intersection
just considered has infinite index in $L$, and $Y$ is infinite.

It follows from~\cite[Remark~4.10 and Proposition~4.11]{BeK} that
$\Comm_\G(L)=L$ and that $L$ has the spectral gap property.
Commensurable subgroups have the same commensurator, so that
$\Comm_\G(H)=L$. The conclusion now follows from Theorem~C.
\end{proof}

Take $X=\G/H_0$ and $w=\diag(-1,-1,1)\in L\setminus H_0$. Since
$H_0$ is normal in $L$, the two points $H_0$ and $wH_0$ are fixed by
$H_0$. Thus it is $L$ on $Y$ that has the spectral gap property.
For the standard block subgroup in~\cite[Example~7.7]{BeK}, the
second fixed point precludes this property on $X$.

\begin{cor}\label{double}
In the above example $Z_X=\beta Y$, $Z_X'=\ba Y$ and
$B_{\sigma_\rho}=C(\fur\G)$. The action on $Z_X$ is non-amenable,
whereas the actions on $Z_X'$ and on $\fur\G$ are amenable. The
nuclear algebra giving $\Env_{\pi_X}$ is $D_X^{\langle w\rangle}$,
where $w$ acts by right translation.
\end{cor}
\begin{proof}
Apply Proposition~\ref{sl} and Theorems B and C. Since $H_0$ is normal
in $L$, \eqref{invariants} applies with $K=H_0$. This identifies the
fixed point algebra.
\end{proof}

In particular, on the double cover the whole algebra $D_X$ does
not embed over $A_X$, although its fixed point algebra gives the
required nuclear embedding. This illustrates the role of the
commensurator in Theorem~C.

\section{Exactness without nuclearity of the prescribed extension}\label{counter}

We first construct a transitive action with scalar Furstenberg--Hamana
boundary. Taking its product with a left--right action will give the
infinite-dimensional boundary of Theorem~D.

\subsection{A scalar boundary}
\begin{prop}\label{scalar}
There is a faithful transitive action of a finitely generated exact group
$\G_0$ on $X_0$ for which $\K(\ell^2 X_0)\subset A_{X_0}$, $X_0$ has
property A, $B_{\pi_{X_0}}=\C$, and $A_{X_0}$ is nonnuclear.
\end{prop}
\begin{proof}
Put $X_0=F_2\sqcup\Z$. Let $F_2\times\Z$ act by left translations on the
respective components, each factor fixing the other component pointwise.
Adjoin the involution interchanging $e\in F_2$ and $0\in\Z$ and fixing
all other points. Conjugating it gives every transposition between the
components. These generate all finitary permutations. Thus the resulting
group of permutations is
\[
                \G_0=\Sym_{\rm fin}(X_0)\rtimes(F_2\times\Z).
\]
Indeed no non-identity translation here has finite support. The normal
group of finitary permutations is locally finite, so the group is exact
by stability of group exactness under extensions~\cite{KW}. The three translation
generators and the involution generate a transitive action. Its Schreier
graph, after deleting loops, is a tree obtained by joining a regular tree
to a line by one edge. Thus $X_0$ has property~A by
\cite[Proposition~8.1]{Tu} and $A_{X_0}$ is exact by Proposition~\ref{roe}.

For a transposition $(x\,y)$ the operator
$\frac12(1-\pi_{X_0}((x\,y)))$ projects onto $\C(\delta_x-\delta_y)$.
With $y$ fixed, the difference vectors span a dense subspace since their
orthogonal complement consists of square-summable constants. Any two
different such vectors have nonzero inner product. Products of their
projections therefore generate all compact operators.

Normalized counting probabilities on $[-n,n]\subset\Z$ are asymptotically
invariant for the generators. A cluster point gives an invariant mean on
$\ell^\infty X_0$, and composition with the diagonal expectation gives a
$\G_0$-invariant state $\omega$ on $\B(\ell^2X_0)$. By
\cite[Example~3.9]{BK} the boundary is scalar. Consequently
$\BB_{\pi_{X_0}}=A_{X_0}$.

Modulo compacts, all finitary permutations disappear. The remaining
generators are block diagonal, with blocks in $\red(F_2)$ and $\red(\Z)$.
The direct sum of these two regular algebras embeds faithfully in the
Calkin algebra since neither contains a nonzero compact. Indeed their
operators commute with right translations and preserve the norm of the
images of translated basis vectors. Projection onto the first block thus
defines a surjection $q_{X_0}(A_{X_0})\to\red(F_2)$. This quotient is
nonnuclear by Lance's theorem~\cite{Lance}. Hence $A_{X_0}$ is nonnuclear.
\end{proof}

\subsection{An infinite-dimensional boundary}
\begin{proof}[Proof of Theorem D]
Let $\G_0\curvearrowright X_0$ and $\omega$ be as in the proof of
Proposition~\ref{scalar}. Let $\Lambda=F_2\times F_2$ act on $Y=F_2$
by left and right translations. This action is faithful since $F_2$
has trivial centre. For $g\in\Lambda\setminus\Delta F_2$, the group
$\Delta F_2\cap g\Delta F_2g^{-1}$ is isomorphic to the centralizer
of a nontrivial element of $F_2$, hence cyclic. Thus $\Delta F_2$ has the spectral gap
property by~\cite[Proposition~4.11]{BeK}. By bi-exactness of $F_2$
and Corollary~\ref{biexact}, $Y$ has Schreier property~A.

Take $\G=\G_0\times\Lambda$ with its product action on $X=X_0\times Y$.
This group is finitely generated and exact, and the action is faithful
and transitive. We have
\[
 A_X=A_{X_0}\otimes_{\min} A_Y,\qquad \K(\ell^2X)\subset A_X .
\]
The second assertion follows by taking tensor products of compact
operators, using Proposition~\ref{blocks} with the index-one cover of
$Y$. Since each tensor factor of $A_X$ is exact, so is $A_X$~\cite{BO}.
Propositions~\ref{roe} and~\ref{fullD} give the asserted properties of
$A_X$, $D_X$ and $I(A_X)$.

The coefficient algebra $D=1\otimes\ell^\infty Y$ realizes $B_{\pi_X}$.
To verify this, any equivariant ucp map $D\to\B(\ell^2X)$ has diagonal
value at $(x_0,e)$ given by a $\Delta F_2$-invariant mean on $Y$. By
spectral gap this is evaluation at $e$. Translating and using characteristic
functions as in Theorem~\ref{finitetheorem} proves uniqueness.
For $y\in Y$ let $V_y:\ell^2 X_0\to\ell^2 X$ send $\xi$ to
$\xi\otimes\delta_y$. The map
\[
 T\longmapsto 1\otimes\big[y\mapsto\omega(V_y^*TV_y)\big]
\]
is ucp and fixes $D$ pointwise. It is equivariant since
$\pi_X(g,s)V_y=V_{sy}\pi_{X_0}(g)$ for $(g,s)\in\G_0\times\Lambda$
and $\omega$ is $\G_0$-invariant. Apply Lemma~\ref{rigid}.

It follows that
\[
                      \BB_{\pi_X}=A_{X_0}\otimes_{\min} D_Y .
\]
Slicing against any state of $D_Y$ and reinserting the unit defines
a conditional expectation onto $A_{X_0}\otimes 1$. Nuclearity of
$\BB_{\pi_X}$ would therefore imply nuclearity of $A_{X_0}$, contradicting
Proposition~\ref{scalar}.
\end{proof}

\begin{rem}
In this example $I(A_X)=\B(\ell^2X)$ and the two intermediate algebras
satisfy $\BB_{\pi_X}\subset D_X$. Hence the failure of nuclearity for
the boundary construction is compatible with a positive answer to
Ozawa's conjecture for the very same $A_X$. The stabilizer at $(0,e)$ is $(\G_0)_0\times\Delta F_2$.
It contains a copy of $F_2\times F_2$ fixing the infinite set
$\Z\times\{e\}$ pointwise. Thus $\HA$ and $\TX$ both fail.
In particular neither of the two FH actions is amenable, by
Theorem~B. The spectrum $Z_X$ is $\beta F_2$ with the action through
$\Lambda$, and even on $Z_X'$ every point is fixed by the
non-amenable group $\G_0$.
Pulling the action back along a surjection from a finite-rank free group
preserves the concrete algebras and all equivariant maps. Hence the
failure of the implication also occurs for a nonfaithful action of a
nonabelian free group.
\end{rem}

\subsection{Comparison of the examples}
All the actions in the table are transitive and the groups are exact,
so $\FH_{\sigma_\rho}$ is equivalent to $\TX$. The column $Z_X'$
records amenability on the non-isolated points. A plus sign indicates
that the condition holds and a minus sign that it fails.\\

\begin{center}
\setlength{\tabcolsep}{5pt}
\renewcommand{\arraystretch}{1.17}
\begin{tabular}{@{}lccccccc@{}}
\hline
Action & $\FH_{\pi_X}$ & $\BA$ & $\FH_{\sigma_\rho}$ & $\HA$ &
$Z_X'$ & $\Nuc_{\pi_X,j}$ & $\Env_{\pi_X,j}$\\
\hline
$F_2$ on itself, orbit realization & $+$ & $+$ & $+$ & $+$ & $+$ & $+$ & $+$\\
Example~\ref{basicfree} & $-$ & $+$ & $+$ & $+$ & $+$ & $+$ & $+$\\
Double cover in Corollary~\ref{double} & $-$ & $+$ & $+$ & $+$ & $+$ & $+$ & $+$\\
$(F_2\times F_2)/(\{e\}\times F_2)$ & $-$ & $-$ & $-$ & $-$ & $-$ & $+$ & $+$\\
Proposition~\ref{scalar} & $-$ & $-$ & $-$ & $-$ & $+$ & $-$ & $-$\\
Theorem~D & $-$ & $-$ & $-$ & $-$ & $-$ & $-$ & $-$\\
\hline
\end{tabular}
\end{center}

In the fourth row the second factor fixes $X$ pointwise and acts
trivially on $Z_X=\fur F_2$, which has no isolated points. The last
two entries in that row follow from Corollary~\ref{normals}. In
Proposition~\ref{scalar} the subgroup $F_2$ fixes $\Z$ pointwise, so
$\HA$ fails. There $Z_X'$ is empty and its action is amenable by
convention.

\section{Acknowledgments}
The author thanks F. R\u{a}dulescu for discussions concerning this work. The author acknowledges the support of the grant SOE-Young Researchers 2024 ”Generalized Akemann-Ostrand Property: Analytical, Dynamical And Rigidity Properties (GAOPADRP)”, CUP: E83C24002550001 and the MIUR Excellence Department Project 2023–2027 MatMod@Tov awarded to the Department of Mathematics, University of Rome Tor Vergata. He also acknowledges the support of INdAM-GNAMPA. OpenAI’s language models were used in developing and checking the arguments and in preparing the manuscript.


\begin{thebibliography}{99}
\bibitem{AOoriginal}
C. A. Akemann and P. A. Ostrand, \emph{On a tensor product
$C^*$-algebra associated with the free group on two generators},
J. Math. Soc. Japan \textbf{27} (1975), 589--599.

\bibitem{AD87}
C. Anantharaman-Delaroche, \emph{Syst\`emes dynamiques non commutatifs
et moyennabilit\'e}, Math. Ann. \textbf{279} (1987), 297--315.
\href{https://doi.org/10.1007/BF01461725}{doi:10.1007/BF01461725}.

\bibitem{AD02}
C. Anantharaman-Delaroche, \emph{Amenability and exactness for
dynamical systems and their $C^*$-algebras}, Trans. Amer. Math. Soc.
\textbf{354} (2002), 4153--4178.
Numbering as in the
\href{https://idpoisson.fr/anantharaman/publications/Exactness02.pdf}{author's version}.

\bibitem{ADnotes}
C. Anantharaman-Delaroche, \emph{On tensor products of group
$C^*$-algebras and related topics}, lecture notes, Centre Bernoulli,
Lausanne, 2007, \S\S5--6,
\href{https://www.idpoisson.fr/anantharaman/publications/Lausanne07.pdf}{pp.~22--32}.

\bibitem{AS}
R. J. Archbold and J. S. Spielberg, \emph{Topologically free actions and
ideals in discrete $C^*$-dynamical systems}, Proc. Edinburgh Math. Soc.
(2) \textbf{37} (1994), 119--124.

\bibitem{Arv}
W. B. Arveson, \emph{Subalgebras of $C^*$-algebras},
Acta Math. \textbf{123} (1969), 141--224.

\bibitem{Bameas}
J. Bassi, \emph{An approach to the study of boundary actions},
\preprint{2305.16277} (2023).

\bibitem{Ba}
J. Bassi, \emph{Examples of non-amenable, boundary-amenable dynamical systems},
Groups Geom. Dyn. (2026), online first,
\href{https://doi.org/10.4171/GGD/995}{doi:10.4171/GGD/995}.
Numbering as in \preprint{2507.19614v3}.

\bibitem{BC}
J. Bassi and R. Conti, \emph{On the inclusion $\mathcal O_2\subset\mathcal Q_2$},
Kyoto J. Math., to appear. \preprint{2505.16759}.

\bibitem{BR}
J. Bassi and F. R\u adulescu,
\emph{An example of a non-amenable dynamical system which is boundary amenable},
Proc. Amer. Math. Soc. \textbf{151} (2023), 2459--2462.
\href{https://doi.org/10.1090/proc/16239}{doi:10.1090/proc/16239}.

\bibitem{BK}
A. Bearden and M. Kalantar,
\emph{Topological boundaries of unitary representations},
Int. Math. Res. Not. IMRN (2021), no.~12, 9425--9457.
Numbering as in \preprint{1901.10937v2}.

\bibitem{BeK}
B. Bekka and M. Kalantar,
\emph{Quasi-regular representations of discrete groups and associated
$C^*$-algebras}, Trans. Amer. Math. Soc. \textbf{373} (2020), 2105--2133.
Numbering as in \preprint{1903.00202}.

\bibitem{Blackadar}
B. Blackadar, \emph{Operator algebras. Theory of $C^*$-algebras and
von Neumann algebras}, Encyclopaedia of Mathematical Sciences,
vol.~122, Springer, Berlin, 2006. Numbering as in the
\href{https://www.bruceblackadar.com/Mathematics/Cycr.pdf}{author's version}.

\bibitem{Braga}
B. M. Braga, \emph{Coarse quotients of metric spaces and embeddings of
uniform Roe algebras}, J. Noncommut. Geom. \textbf{16} (2022), 1337--1361.

\bibitem{BFV}
B. M. Braga, I. Farah and A. Vignati, \emph{Embeddings of uniform
Roe algebras}, Comm. Math. Phys. \textbf{377} (2020), 1853--1882.

\bibitem{BFV2}
B. M. Braga, I. Farah and A. Vignati, \emph{Operator norm localization
property for equi-approximable families of projections},
J. Noncommut. Geom. \textbf{18} (2024), 657--680.

\bibitem{BKKO}
E. Breuillard, M. Kalantar, M. Kennedy and N. Ozawa,
\emph{$C^*$-simplicity and the unique trace property for discrete groups},
Publ. Math. Inst. Hautes \'{E}tudes Sci. \textbf{126} (2017), 35--71.
Numbering as in \preprint{1410.2518}.

\bibitem{BO}
N. P. Brown and N. Ozawa, \emph{$C^*$-algebras and finite-dimensional
approximations}, Graduate Studies in Mathematics, vol.~88, American
Mathematical Society, Providence, RI, 2008.

\bibitem{BEW}
A. Buss, S. Echterhoff and R. Willett, \emph{Injectivity, crossed
products, and amenable group actions}, in \emph{$K$-Theory in Algebra,
Analysis and Topology}, Contemp. Math. \textbf{749} (2020), 105--137.
\href{https://doi.org/10.1090/conm/749/15069}{doi:10.1090/conm/749/15069}.
Numbering as in \preprint{1904.06771}.

\bibitem{Choi}
M.-D. Choi, \emph{A Schwarz inequality for positive linear maps on
$C^*$-algebras}, Illinois J. Math. \textbf{18} (1974), 565--574.

\bibitem{CEprod}
M.-D. Choi and E. G. Effros, \emph{Injectivity and operator spaces},
J. Funct. Anal. \textbf{24} (1977), 156--209.

\bibitem{GMRS}
R. Gitik, M. Mitra, E. Rips and M. Sageev, \emph{Widths of subgroups},
Trans. Amer. Math. Soc. \textbf{350} (1998), 321--329.

\bibitem{Green}
P. Green, \emph{The local structure of twisted covariance algebras},
Acta Math. \textbf{140} (1978), 191--250.

\bibitem{Ha}
M. Hamana, \emph{Injective envelopes of operator systems},
Publ. Res. Inst. Math. Sci. \textbf{15} (1979), 773--785.

\bibitem{HK}
Y. Hartman and M. Kalantar, \emph{Tight inclusions of $C^*$-dynamical
systems}, Groups Geom. Dyn. \textbf{18} (2024), 67--90.

\bibitem{Hul}
A. Hulanicki, \emph{Groups whose regular representation weakly contains
all unitary representations}, Studia Math. \textbf{24} (1964), 27--59.

\bibitem{JV}
P. Julg and A. Valette, \emph{$K$-theoretic amenability for
$\mathrm{SL}_2(\mathbb Q_p)$, and the action on the associated tree},
J. Funct. Anal. \textbf{58} (1984), 194--215.

\bibitem{KK}
M. Kalantar and M. Kennedy, \emph{Boundaries of reduced $C^*$-algebras of
discrete groups}, J. Reine Angew. Math. \textbf{727} (2017), 247--267.
Numbering as in \preprint{1405.4359}.

\bibitem{Kap}
I. Kapovich, \emph{The geometry of relative Cayley graphs for subgroups
of hyperbolic groups}, \preprint{math/0201045} (2002).

\bibitem{Kat}
M. Kat\v etov, \emph{A theorem on mappings}, Comment. Math. Univ.
Carolin. \textbf{8} (1967), 431--433.

\bibitem{KW}
E. Kirchberg and S. Wassermann, \emph{Permanence properties of
$C^*$-exact groups}, Doc. Math. \textbf{4} (1999), 513--558.

\bibitem{Lance}
C. Lance, \emph{On nuclear $C^*$-algebras},
J. Funct. Anal. \textbf{12} (1973), 157--176.

\bibitem{Ni}
H. Nishikawa, \emph{$C^*$-exactness and property A for group actions},
J. Funct. Anal. \textbf{289} (2025), no.~12, Paper No.~111164.
\preprint{2407.16130}.

\bibitem{OzK}
N. Ozawa, \emph{A Kurosh-type theorem for type $\mathrm{II}_1$ factors},
Int. Math. Res. Not. (2006), Art. ID 97560, 21 pp.
\preprint{math/0401121}.

\bibitem{Oz}
N. Ozawa, \emph{Boundaries of reduced free group $C^*$-algebras},
Bull. Lond. Math. Soc. \textbf{39} (2007), 35--38.

\bibitem{OS}
N. Ozawa and Y. Suzuki, \emph{On characterizations of amenable
$C^*$-dynamical systems and new examples}, Selecta Math. (N.S.)
\textbf{27} (2021), Paper No.~92. \preprint{2011.03420}.

\bibitem{RW}
J. Roe and R. Willett, \emph{Ghostbusting and property A},
J. Funct. Anal. \textbf{266} (2014), 1674--1684.
\preprint{1303.6532}.

\bibitem{Sako}
H. Sako, \emph{Property A for coarse spaces}, Topology Appl. \textbf{300} (2021), Paper No.~107751. Numbering as in \preprint{1303.7027}.

\bibitem{Serre}
J.-P. Serre, \emph{Trees}, Springer-Verlag, Berlin--New York, 1980.

\bibitem{Sk}
G. Skandalis, \emph{Une notion de nucl\'earit\'e en $K$-th\'eorie
(d'apr\`es J. Cuntz)}, $K$-Theory \textbf{1} (1988), 549--573.

\bibitem{STY}
G. Skandalis, J.-L. Tu and G. Yu,
\emph{The coarse Baum--Connes conjecture and groupoids},
Topology \textbf{41} (2002), 807--834.

\bibitem{Stin}
W. F. Stinespring, \emph{Positive functions on $C^*$-algebras},
Proc. Amer. Math. Soc. \textbf{6} (1955), 211--216.

\bibitem{Th}
H. Thiel, \emph{Diffuse traces and Haar unitaries},
Amer. J. Math. \textbf{146} (2024), no.~5,
\href{https://doi.org/10.1353/ajm.2024.a937944}{doi:10.1353/\allowbreak ajm.2024.a937944}.

\bibitem{Tu}
J.-L. Tu, \emph{Remarks on Yu's property A for discrete metric spaces and
groups}, Bull. Soc. Math. France \textbf{129} (2001), 115--139.

\bibitem{Wang}
Y. Wang, \emph{Solid group von Neumann algebras beyond biexactness},
\preprint{2612.15272v1} (2026).

\bibitem{Yu}
G. Yu, \emph{The coarse Baum--Connes conjecture for spaces which
admit a uniform embedding into Hilbert space},
Invent. Math. \textbf{139} (2000), 201--240.
\end{thebibliography}
\end{document}